\documentclass[reqno, 12pt]{amsart}

\usepackage[]{_pascal/_pascal}
\usepackage{tikz}
\usetikzlibrary{calc,backgrounds,arrows.meta}

\usetikzlibrary{decorations.pathreplacing}

\foreach \l in {2,...,8}{%
  \pgfmathtruncatemacro\p{100*(\l-2)/6}%
  \xglobal\colorlet{D\l}{red!\p!blue}%
}

\foreach \i in {1,...,4}{%
  \pgfmathtruncatemacro\p{100*(\i-1)/3}%
  \xglobal\colorlet{R\i}{red!\p!blue}%
}
\ifdefined\gridpos\else\newcount\gridpos\fi

\newcommand{\cX}{\mathcal{X}}
\newcommand{\cY}{\mathcal{Y}}
\newcommand{\cZ}{\mathcal{Z}}
\newcommand{\N}{\mathbb{N}}

\usepackage{tikz}

\newcommand{\pthree}{%
\begin{tikzpicture}[every node/.style={fill=black, circle, inner sep=0.5pt, outer sep = 0}, scale=0.2,baseline= -0.5mm]
    \node (a) at (0,0) {};
    \node (b) at (1,0) {};
    \node (c) at (2,0) {};    
    \path[draw] (a) to[bend left = 60] (b);
    \path[draw] (b) to[bend left = 60] (c);
\end{tikzpicture}\xspace
}

\newcommand{\chord}{%
\begin{tikzpicture}[every node/.style={fill=black, circle, inner sep=0.5pt, outer sep = 0}, scale=0.2,baseline= -0.5mm]
    \node (a) at (0,0) {};
    \node (b) at (1,0) {};
    \node (c) at (2,0) {};    
    \path[draw] (a) to[bend left = 60] (b);
    \path[draw] (a) to[bend left = 60] (c);
\end{tikzpicture}\xspace
}

\newcommand{\chordrev}{%
\begin{tikzpicture}[every node/.style={fill=black, circle, inner sep=0.5pt, outer sep = 0}, scale=0.2,baseline= -0.5mm]
    \node (c) at (0,0) {};
    \node (b) at (1,0) {};
    \node (a) at (2,0) {};    
    \path[draw] (a) to[bend left = -60] (b);
    \path[draw] (a) to[bend left = -60] (c);
\end{tikzpicture}\xspace
}

\newcommand{\extchord}{%
\begin{tikzpicture}[every node/.style={fill=black, circle, inner sep=0.5pt, outer sep = 0}, scale=0.2,baseline= -0.5mm]
    \node[fill=none] (start) at (-1,0) {\footnotesize{$_{(k)}$}};   
    \node[fill=none] (end) at (3,0) {\footnotesize{$_{(k)}$}};   
    \node (a) at (0,0) {};
    \node (b) at (1,0) {};
    \node (c) at (2,0) {};        
    \path[draw] (a) to[bend left = 60] (b);
    \path[draw] (a) to[bend left = 60] (c);
\end{tikzpicture}\xspace
}

\newcommand{\extchordrev}{%
\begin{tikzpicture}[every node/.style={fill=black, circle, inner sep=0.5pt, outer sep = 0}, scale=0.2,baseline= -0.5mm]
    \node[fill=none] (start) at (-1,0) {\footnotesize{$_{(k)}$}};   
    \node[fill=none] (end) at (3,0) {\footnotesize{$_{(k)}$}};   
    \node (c) at (0,0) {};
    \node (b) at (1,0) {};
    \node (a) at (2,0) {};        
    \path[draw] (a) to[bend left = -60] (b);
    \path[draw] (a) to[bend left = -60] (c);
\end{tikzpicture}\xspace
}

\newcommand{\abab}{%
\begin{tikzpicture}[every node/.style={fill=black, circle, inner sep=0.5pt, outer sep = 0}, scale=0.2,baseline= -0.5mm]
    \node (a1) at (0,0) {};
    \node (b1) at (1,0) {};
    \node (a2) at (2,0) {};    
    \node (b2) at (3,0) {};    
    \path[draw] (a1) to[bend left = 60] (a2);
    \path[draw] (b1) to[bend left = 60] (b2);
\end{tikzpicture}\xspace
}

\newcommand{\ababk}{%
\begin{tikzpicture}[every node/.style={fill=black, circle, inner sep=0.5pt, outer sep = 0}, scale=0.2,baseline= -0.5mm]
    \node (a1) at (0,0) {};
    \node[fill=none] (k1) at (1,0) {\footnotesize{$_{(k)}$}};   
    \node (b1) at (2,0) {};
    \node[fill=none] (k2) at (3,0) {\footnotesize{$_{(k)}$}};   
    \node (a2) at (4,0) {};    
    \node[fill=none] (k3) at (5,0) {\footnotesize{$_{(k)}$}};   
    \node (b2) at (6,0) {};    
    \path[draw] (a1) to[bend left = 70] (a2);
    \path[draw] (b1) to[bend left = 70] (b2);
\end{tikzpicture}\xspace
}

\newcommand{\extababk}{%
\begin{tikzpicture}[every node/.style={fill=black, circle, inner sep=0.5pt, outer sep = 0}, scale=0.2,baseline= -0.5mm]
    \node[fill=none] (start) at (-1,0) {\footnotesize{$_{(k)}$}};   
    \node[fill=none] (end) at (7,0) {\footnotesize{$_{(k)}$}};   
    \node (a1) at (0,0) {};
    \node[fill=none] (k1) at (1,0) {\footnotesize{$_{(k)}$}};   
    \node (b1) at (2,0) {};
    \node[fill=none] (k2) at (3,0) {\footnotesize{$_{(k)}$}};   
    \node (a2) at (4,0) {};    
    \node[fill=none] (k3) at (5,0) {\footnotesize{$_{(k)}$}};   
    \node (b2) at (6,0) {};    
    \path[draw] (a1) to[bend left = 70] (a2);
    \path[draw] (b1) to[bend left = 70] (b2);
\end{tikzpicture}\xspace
}

\newcommand{\aabb}{%
\begin{tikzpicture}[every node/.style={fill=black, circle, inner sep=0.5pt, outer sep = 0}, scale=0.2,baseline= -0.5mm]
    \node (a1) at (0,0) {};
    \node (a2) at (1,0) {};
    \node (b1) at (2,0) {};    
    \node (b2) at (3,0) {};    
    \path[draw] (a1) to[bend left = 60] (a2);
    \path[draw] (b1) to[bend left = 60] (b2);
\end{tikzpicture}\xspace
}

\newcommand{\abba}{%
\begin{tikzpicture}[every node/.style={fill=black, circle, inner sep=0.5pt, outer sep = 0}, scale=0.2,baseline= -0.5mm]
    \node (a1) at (0,0) {};
    \node (b1) at (1,0) {};
    \node (b2) at (2,0) {};    
    \node (a2) at (3,0) {};    
    \path[draw] (a1) to[bend left = 70] (a2);
    \path[draw] (b1) to[bend left = 45] (b2);
\end{tikzpicture}\xspace
}

\newcommand{\jj}{%
\begin{tikzpicture}[every node/.style={fill=black, circle, inner sep=0.5pt, outer sep = 0}, scale=0.2]
    \node (x) at (0,0) {};
    \node (y) at (1,0) {};
    \node (z) at (2,0) {};    
    \path[draw] (x) to[bend left = 45] (y);
    \path[draw] (x) to[bend left = 60] (z);
\end{tikzpicture}\xspace
}

\newcommand{\ttriangle}{%
\begin{tikzpicture}[every node/.style={fill=black, circle, inner sep=0.5pt, outer sep = 0}, scale=0.2]
    \node (x) at (0,0) {};
    \node (y) at (1,0) {};
    \node (z) at (2,0) {};    
    \path[draw] (x) to[bend left = 45] (y);
    \path[draw] (y) to[bend left = 45] (z);
    \path[draw] (x) to[bend left = 60] (z);
\end{tikzpicture}\xspace
}

\newcommand{\bad}{%
\begin{tikzpicture}[every node/.style={fill=black, circle, inner sep=0.5pt, outer sep = 0}, scale=0.2]
    \node (s) at (0,0) {};
    \node (p) at (1,0) {};
    \node (q) at (2,0) {};
    \node (r) at (3,0) {};
    \path[draw] (s) to[bend left = 60] (p);
    \path[draw] (s) to[bend left = 60] (r);
\end{tikzpicture}\xspace
}

\newcommand{\cad}{%
	\begin{tikzpicture}[every node/.style={fill=black, circle, inner sep=0.5pt, outer sep = 0}, scale=0.2]
		\node (s) at (0,0) {};
		\node (p) at (1,0) {};
		\node (q) at (2,0) {};
		\node (r) at (3,0) {};
		\path[draw] (s) to[bend left = 60] (q);
		\path[draw] (s) to[bend left = 60] (r);
	\end{tikzpicture}\xspace
}

\newcommand{\adb}{%
\begin{tikzpicture}[every node/.style={fill=black, circle, inner sep=0.5pt, outer sep = 0}, scale=0.2]
    \node (s) at (0,0) {};
    \node (p) at (1,0) {};
    \node (q) at (2,0) {};
    \node (r) at (3,0) {};
    \path[draw] (s) to[bend left = 60] (r);
    \path[draw] (p) to[bend left = 60] (r);
\end{tikzpicture}\xspace
}

\newcommand{\acbd}{%
\begin{tikzpicture}[every node/.style={fill=black, circle, inner sep=0.5pt, outer sep = 0}, scale=0.2]
    \node (s) at (0,0) {};
    \node (p) at (1,0) {};
    \node (q) at (2,0) {};
    \node (r) at (3,0) {};
    \path[draw] (s) to[bend left = 60] (q);
    \path[draw] (p) to[bend left = 20] (q);
    \path[draw] (p) to[bend left = 60] (r);
\end{tikzpicture}\xspace
}

\newcommand{\abcabc}{%
\begin{tikzpicture}[every node/.style={fill=black, circle, inner sep=0.5pt, outer sep = 0}, scale=0.2]
    \node (s) at (0,0) {};
    \node (p) at (1,0) {};
    \node (q) at (2,0) {};
    \node (r) at (3,0) {};
    \node (t) at (4,0) {};
    \node (u) at (5,0) {};
    \path[draw] (s) to[bend left = 60] (r);
    \path[draw] (p) to[bend left = 60] (t);
    \path[draw] (q) to[bend left = 60] (u);
\end{tikzpicture}\xspace
}

\newcommand{\adc}{%
	\begin{tikzpicture}[every node/.style={fill=black, circle, inner sep=0.5pt, outer sep = 0}, scale=0.2]
		\node (a) at (0,0) {};
		\node (b) at (1,0) {};
		\node (c) at (2,0) {};
		\node (d) at (3,0) {};
		\path[draw] (a) to[bend left = 60] (d);
		\path[draw] (c) to[bend left = 60] (d);
	\end{tikzpicture}\xspace
}

\newcommand{\claw}{%
\begin{tikzpicture}[every node/.style={fill=black, circle, inner sep=0.5pt, outer sep = 0}, scale=0.2]
    \node (a) at (0,0) {};
    \node (b) at (1,0) {};
    \node (c) at (2,0) {};
    \node (d) at (3,0) {};
    \path[draw] (a) to[bend left = 60] (b);
    \path[draw] (a) to[bend left = 60] (c);
    \path[draw] (a) to[bend left = 60] (d);
\end{tikzpicture}\xspace
}

\newcommand{\revclaw}{%
\begin{tikzpicture}[every node/.style={fill=black, circle, inner sep=0.5pt, outer sep = 0}, scale=0.2]
    \node (a) at (0,0) {};
    \node (b) at (1,0) {};
    \node (c) at (2,0) {};
    \node (d) at (3,0) {};
    \path[draw] (a) to[bend left = 60] (d);
    \path[draw] (b) to[bend left = 60] (d);
    \path[draw] (c) to[bend left = 60] (d);
\end{tikzpicture}\xspace
}

\newcommand{\cref}[1]{\zcref{#1}}

\hypersetup{
    pdftitle={Treewidth versus Hadwiger number: Forbidden ordered patterns},
    pdfauthor={J. Pascal Gollin, Marta Piecyk, Paweł Rzążewski},
}

\newcommand{\had}{\ensuremath{\mathsf{had}}}
\newcommand{\tw}{\ensuremath{\mathsf{tw}}}

\newcommand{\halftoone}{\ensuremath{[\nicefrac{1}{2},1)}}

\begin{document}

\author[Gollin]{J.~Pascal Gollin$^\dagger$}
\address[$\dagger$]{FAMNIT, University of Primorska, Koper, Slovenia}
\email{\tt pascal.gollin@famnit.upr.si}

\author[Piecyk]{Marta Piecyk$^\ddagger$}
\address[$\ddagger$]{CISPA Helmholtz Center for Information Security, Saarbr\"ucken, Germany}
\email{\tt marta.piecyk@cispa.de}

\author[Rzążewski]{Paweł Rzążewski$^\parallel$}
\address[$\parallel$]{Warsaw University of Technology, Warsaw, Poland}
\email{\tt pawel.rzazewski@pw.edu.pl}

\title[Treewidth versus Hadwiger number: Forbidden ordered patterns]{Treewidth versus Hadwiger number:\\ Forbidden ordered patterns}

\date{December 15, 2027}



\begin{abstract}
    In a hereditary graph class~$\mathcal{G}$, the treewidth of a graph in~$\mathcal{G}$ is bounded by a non-decreasing function of the size of a largest clique minor of the graph if and only if the class~$\mathcal{G}$ excludes some planar graph as an induced minor. 
    Campbell et al.~(arXiv 2024)~conjectured that such a bounding function can always be chosen to be linear. 
    They also initiated the study of their conjecture on graphs that admit an ordering avoiding a certain pattern.
    In particular, they showed that the conjecture holds for graphs that can be ordered to avoid two crossing anticomplete edges.

    In this work, we show that for every ordered graph~$H$, the class of graphs that admit an ordering avoiding~$H$ as an induced pattern is either linearly treewidth-Hadwiger bounded or not treewidth-Hadwiger bounded at all, and we characterize the ordered graphs~$H$ for which the former holds. 
\end{abstract}

\maketitle

\section{Introduction}

\paragraph{Treewidth vs.\ Hadwiger number}
One of the central parameters in structural graph theory is the \emph{treewidth} $\tw(G)$ of a graph~$G$, which, intuitively speaking, measures how closely~$G$ resembles a tree.
Treewidth plays a key role in structural descriptions of graph classes~\cite{RobertsonSeymour:1986:GM5} and has numerous algorithmic applications~\cite{Bodlaender:1998:TreewidthSurvey,CyganFKLMPPS:2015:ParameterizedAlgorithms}.
The \emph{Hadwiger number}~$\had(G)$ is the largest integer~$h$ such that~$G$ contains the complete graph~$K_h$ as a minor.
Although~${\had(G) \leq \tw(G)+1}$, no converse bound holds in general: planar grids have arbitrarily large treewidth but Hadwiger number at most four.
It is therefore natural to ask which hereditary (i.e., closed under vertex deletion) graph classes admit a bound on treewidth in terms of Hadwiger number, and how quickly such a bound must grow.
A hereditary graph class~$\mathcal{G}$ is \emph{${(\tw,\had)}$-bounded} if there is a non-decreasing function~$f \colon \N \to \N_+$ such that~${\tw(G) \leq f(\had(G))}$ for every~${G \in \mathcal{G}}$.
We call~$f$ a \emph{$(\tw,\had)$-bounding function} of~$\mathcal{G}$, and we say that~$\mathcal{G}$ is \emph{linearly ${(\tw,\had)}$-bounded} if it has a linear $(\tw,\had)$-bounding function.

Since planar graphs have Hadwiger number at most four, a ${(\tw,\had)}$-bounded class cannot contain planar graphs of arbitrarily large treewidth.
On the other hand, excluding a planar graph as an induced minor\footnote{A graph~$H$ is an \emph{induced minor} of a graph~$G$ if it can be obtained from~$G$ by deleting vertices and contracting edges, with parallel edges suppressed.} is sufficient for ${(\tw,\had)}$-boundedness.
This is a somewhat folkloric consequence of Robertson and Seymour's Grid Theorem~\cite{RobertsonSeymour:1986:GM5} and Flat Wall Theorem~\cite{RobertsonSeymour:1995:GM13}, and related variants have appeared several times in recent years~\cite{AboulkerAKST:2021:evenholefreetw, AbrishamiACHS:2024:ISTD7, Bonnet:2025:SparseInducedSubgraphs}.
Campbell et al.~\cite{CampbellDDFGHHWWY:2024} initiated the systematic study of ${(\tw,\had)}$-bounded graph classes, including the growth of their bounding functions.
Among other results, they showed that a hereditary graph class is ${(\tw,\had)}$-bounded if and only if it excludes some planar graph as an induced minor~\cite[Theorem~2]{CampbellDDFGHHWWY:2024}.
They also conjectured that such a bounding function can always be taken to be linear.

\begin{conjecture}[{Campbell et al.~\cite[Conjecture~3]{CampbellDDFGHHWWY:2024}}]
    \label{conj:main}
    Every ${(\tw,\had)}$-bounded hereditary graph class is linearly ${(\tw,\had)}$-bounded.
\end{conjecture}

This conjecture has been confirmed for various graph classes, including graphs of bounded tree-independence number~\cite{DallardGM:2026}, circle graphs~\cite{HickingbothamIMW:2024:Circlegraphs}, bounded-rank perturbations of circle graphs~\cite{CampbellDDFGHHWWY:2024}, (some generalizations of) outer-string graphs~\cite{CampbellDDFGHHWWY:2024}, even-hole-free graphs~\cite{DallardGM:2026}, and some other classes~\cite{DallardGM:2026}.
Moreover, Dallard et al.~\cite{DallardGM:2026} proved a weakening of \zcref{conj:main} to {quasi-linear} $(\tw,\had)$-boundedness, under the possibly stronger assumption that every graph in the class has \textsl{dominated balanced separators}, that is, balanced separators dominated by a constant number of vertices.
Gartland and Lokshtanov conjectured that this condition is equivalent to excluding a planar graph as an induced minor; see~\cite{Gartland:2023:Thesis}.

\paragraph{Ordered and orderable graphs}
An \emph{ordered graph} is a graph together with a linear ordering of its vertex set.
For ordered graphs~$G$ and~$H$, we say that~$G$ \emph{contains}~$H$ if some induced subgraph of~$G$ is isomorphic to~$H$ via an isomorphism that preserves the orderings; otherwise, $G$ is \emph{$H$-free}.
In this context, $H$ is often called a \emph{pattern}.
Ordered graphs are useful for converting geometric and topological problems into combinatorial ones~\cite{PachTomon:2019:Bicliques,DaviesKMW:2023:PolygonVisibility}, and there is a growing body of work on them.
Classical extremal questions have been studied extensively in the ordered setting, including Tur\'an-type problems~\cite{PachTardos:2006:ForbiddenPaths,KorandiTTW:2019:OrderedForests} (see also the survey of Tardos~\cite{Tardos:2019:OrderedSurvey}), Ramsey-type problems~\cite{ConlonFLS:2017:OrderedRamsey,BalkoCKK:2020:OrderedRamsey,DudekGR:2024:OrderedMatchings}, Erd\H{o}s--Hajnal-type problems~\cite{PachTomon:2021:MonotonePaths,ScottSS:2022:PurePairs6}, and saturation problems~\cite{BoskovicKeszegh:2023:Saturation}.
More recently, classes of ordered graphs defined by forbidden patterns have been studied from the structural~\cite{AxenovichRU:2018:ChromaticOrdered,DaviesKMW:2023:PolygonVisibility,BrianskiDW:2022:OrderedMatchingsTalk} and algorithmic~\cite{BielinskiPR:2026:MWISOrdered,HajebiLS:2024:List3ColOrdered,PiecykR:2026:ListColOrdered} perspectives.

We follow this line of research and study \zcref{conj:main} for graph classes defined by forbidden patterns.
Throughout the paper, we adopt the pictorial notation for small ordered graphs~\cite{BielinskiPR:2026:MWISOrdered,HajebiLS:2024:List3ColOrdered,PiecykR:2026:ListColOrdered}, with the vertices drawn from left to right according to the ordering.
For example, \abab is the ordered graph with vertices~$1,2,3,4$ in natural order and edges~$13$ and~$24$.
Moreover, the label~$(k)$ stands for~$k$ consecutive isolated vertices.
For example, \extababk is the ordered graph with vertices~$1,\ldots,5k+4$ in natural order and edges~$(k+1)(3k+3)$ and~$(2k+2)(4k+4)$.

Campbell et al.~\cite{CampbellDDFGHHWWY:2024} studied $(\tw,\had)$-boundedness of \abab-free ordered graphs: they showed that every such graph~$G$ satisfies~${\tw(G) \leq 15\had(G)-2}$~\cite[Theorem~23]{CampbellDDFGHHWWY:2024}.

Note that treewidth and Hadwiger number are parameters of the underlying graph and do not depend on the ordering.
Thus, the result above is in fact a statement about the class of all graphs that admit a \abab-free ordering.
This leads to the following definition.
Given an ordered graph~$H$, a graph~$G$ is \emph{$H$-free-orderable} if there exists a linear ordering~$\prec$ of~$V(G)$ such that the ordered graph~$(G,\prec)$ is $H$-free.
For every ordered graph~$H$, the class of $H$-free-orderable graphs is hereditary, as the restriction of an $H$-free ordering of a graph to any subset of its vertices is again $H$-free.
In this terminology, the result of Campbell et al.\ reads as follows.

\begin{theorem}[{Campbell et al.~\cite[Theorem~23]{CampbellDDFGHHWWY:2024}}]
    \label{thm:campbell}
    Every \abab-free-orderable graph~$G$ satisfies~${\tw(G) \leq 15\had(G)-2}$.
\end{theorem}

Since every outer-string graph is \abab-free-orderable~\cite{DaviesKMW:2023:PolygonVisibility} (see also~\cite[Lemma~25]{CampbellDDFGHHWWY:2024}), \zcref{thm:campbell} in particular confirms \zcref{conj:main} for outer-string graphs.
Campbell et~al.\ asked which other patterns yield linearly $(\tw,\had)$-bounded classes.

\begin{problem}[{Campbell et al.~\cite[Open~Problem~26]{CampbellDDFGHHWWY:2024}}]
    \label{prob:campbell}
    For which ordered graphs~$H$ is the class of $H$-free-orderable graphs linearly $(\tw,\had)$-bounded?
\end{problem}

\paragraph{Our contribution}
We fully resolve \zcref{prob:campbell}.
It turns out that, for every ordered graph~$H$, the class of $H$-free-orderable graphs is either linearly $(\tw,\had)$-bounded or not $(\tw,\had)$-bounded at all.
In particular, \zcref{conj:main} holds for all classes of $H$-free-orderable graphs.
Our main result is the following.

\begin{theorem}[store=mainthm]
    \label{thm:main}
    Let $H$ be a fixed ordered graph.
    The class of $H$-free-orderable graphs is:
    \begin{enumerate}
            \item linearly $(\tw,\had)$-bounded if $H$ is an induced subgraph of a graph in \[\bigcup_{k \geq 0} \{ \extchord, \extchordrev, \extababk\},\]\label{it:bounded}
            \item not $(\tw,\had)$-bounded otherwise.\label{it:unbounded}
    \end{enumerate}
\end{theorem}

For~${H = \abab}$, our proof gives the bound~${\tw(G) \leq 12\had(G)+4}$ for every \abab-free-orderable graph~$G$ (see \zcref{thm:ababk}), which slightly improves the multiplicative constant in \zcref{thm:campbell}.

\paragraph{Organization of the paper}
The paper is organized as follows.
In \zcref{sec:prelims}, we introduce notation and collect the tools that we use.
In \zcref{sec:grids}, we prove \zcref{thm:main}~\ref{it:unbounded}.
For every ordered graph~$H$ not covered by \zcref{thm:main}~\ref{it:bounded} and every positive integer~$n$, we construct an ordering of the $n \times n$ grid that avoids~$H$, even as a not necessarily induced ordered subgraph.
As grids are planar, they have Hadwiger number at most four, but their treewidth is unbounded.
In \zcref{sec:bounded}, we prove \zcref{thm:main}~\ref{it:bounded}.
We first show that adding isolated vertices at the beginning or at the end of a pattern preserves linear $(\tw,\had)$-boundedness (\zcref{sec:pacman}).
This reduces the problem to the patterns~\chord, \chordrev, and~\ababk.
The first two are easy to handle, as graphs admitting a \chord-free or a \chordrev-free ordering are chordal (\zcref{sec:chord}).
For \ababk-free-orderable graphs, we find balanced separators whose size is linear in the Hadwiger number, which yields a linear bound on the treewidth (\zcref{sec:ababk}).

\section{Preliminaries}
\label{sec:prelims}

For an integer~$n$, we denote by~${[n]}$ the set of positive integers at most~$n$. 
All graphs in this paper are finite and simple. 
For standard graph theory notation not introduced here we refer the reader to~\cite{Diestel:2025:GraphTheory}. 

Let~$G$ be a graph with vertex set~$V(G)$ and edge set~$E(G)$. 
For a positive integer~$n$, let~$K_{n}$ denote the complete graph with~$n$ vertices, and let $\boxplus_{n}$ denote the $n \times n$ grid. 

For a set~${X \subseteq V(G)}$, we write $N_G(X)$ for the \emph{open neighborhood of~$X$}, that is, the set ${\{ v \in V(G) \ \mid \ \exists w \in X, vw \in E(G) \} \setminus X}$, 
and we write $N_G[X]$ for the \emph{closed neighborhood of~$X$}, that is, the set ${\{ v \in V(G) \ \mid \ \exists w \in X, vw \in E(G) \} \cup X}$. 
If~${X = \{v\}}$, then we write~$N_G(v)$ and~$N_G[v]$ for the respective neighborhoods. 
Slightly abusing notation, we may drop the subscript if the ambient graph is clear from context. 
For disjoint subsets $X,Y\subseteq V(G)$, we say that $X$ and $Y$ are \emph{anticomplete} if there is no edge with one endpoint in $X$ and the other in $Y$.

The \emph{independence number of~$G$}, denoted by~$\alpha(G)$, is the maximum size of an independent set in~$G$. 
The \emph{clique number of~$G$}, denoted by~$\omega(G)$, is the maximum size of a clique in~$G$.

\paragraph{Ordered graphs}
An \emph{ordered graph}~$(G,\prec)$ is a pair consisting of a graph~$G$ and a linear ordering~$\prec$ on~$V(G)$. 
By slight abuse of notation, we will often refer to~$G$ as the ordered graph. 
Moreover, if~$G'$ is a subgraph (or an induced subgraph) of~$G$, when we refer to~$(G',\prec)$, we actually consider the restriction of~$\prec$ to~$V(G')$. 
We may also just say that~$G'$ is an ordered subgraph (or induced ordered subgraph, respectively) of the ordered graph~$G$. 

We say two ordered graphs~$(G,\prec_G)$ and~$(H,\prec_H)$ are isomorphic if there exists an order-preserving bijection~${\varphi \colon V(G) \to V(H)}$ that is a graph isomorphism. 

Let ${u,v\in V(G)}$. 
We say that~$u$ is a \emph{forward} (resp.~\emph{backward}) \emph{neighbor} of~$v$ if~${uv \in E(G)}$ and~${v \prec u}$ (resp.~${u \prec v}$). 


Let~${uv,xy \in E(G)}$ be two edges with four distinct endpoints where~${u \prec v}$ and~${x \prec y}$. 
We say that~$uv$ and~$xy$ \emph{cross} if~${u \prec x \prec v \prec y}$ or~${x \prec u \prec y \prec v}$. 
For two sets~${X,Y \subseteq V(G)}$, we write~${X \prec Y}$ if~${x \prec y}$ for every~${x \in X}$ and every~${y \in Y}$. 
Moreover, we write~${x \prec Y}$ if~${x \prec y}$ for every~${y \in Y}$, and we write~$X \prec y$ if~${x \prec y}$ for every~${x \in X}$. 

For an ordered graph~$H$, we say that an ordered graph $G$ is \emph{$H$-free} if no induced ordered subgraph of $G$ is isomorphic to~$H$, and similarly we say that $G$ is \emph{$H$-subgraph-free} if $G$ does not contain an ordered subgraph isomorphic to~$H$.
For a set $\mathcal{F}$ of ordered graphs, we say an ordered graph~$G$ is $\mathcal{F}$-(subgraph-)free if it is $H$-(subgraph-)free for every~${H \in \mathcal{F}}$. 

Given an ordered graph~$H$ (or a set~$\mathcal{F}$ of ordered graphs) and a graph~$G$, we say an ordering~$\prec$ of~$G$ is \emph{$H$-{(subgraph-)}free} (or \emph{$\mathcal{F}$-{(subgraph-)}free}), if~$(G,\prec)$ is $H$-{(subgraph\nobreakdash-)}free (or $\mathcal{F}$-{(subgraph-)}free, respectively). 
Similarly, we say~$G$ is \emph{$H$-(subgraph-)free-orderable} (or \emph{$\mathcal{F}$-{(subgraph-)}free-orderable}), if~$G$ admits an {$H$-(subgraph-)free} (or {$\mathcal{F}$-{(subgraph-)}free}) ordering

\paragraph{Clique minors}
Throughout the paper, we implicitly use the fact that if $G'$ is a(n induced) subgraph or minor of $G$, then $\had(G') \leq \had(G)$.

We will also need the following fundamental result of Duchet and Meyniel stating that every large graph either has a large independent set or a large clique minor. 

\begin{theorem}[Duchet, Meyniel \cite{DM82}]
    \label{thm:duchetmeyniel}
    For every graph~$G$, 
    \[
        (2 \cdot \alpha(G)-1) \cdot \had(G) \geq \lvert V(G) \rvert.
    \]
\end{theorem}

\paragraph{Paths, linkages, and separators}
Let~$G$ be a graph. 
A path~$P$ is a \emph{$(u,v)$-path} if both~$u$ and~$v$ are endvertices of~$P$. 

Given sets~$A,B \subseteq V(G)$, we say that a path~$P$ is an \emph{$(A,B)$-path} if there are vertices~${a \in A}$ and~${b \in B}$ such that~$P$ is an~$(a,b)$-path whose internal vertices are disjoint from~${A \cup B}$.
An \emph{$(A,B)$-linkage} is a family of pairwise vertex-disjoint $(A,B)$-paths. 
We call a set~${S \subseteq V(G)}$ an~\emph{$(A,B)$-separator} if~$S$ meets every~$(A,B)$-path. 
We call an~$(A,B)$-linkage consisting only of paths of length~$1$ an \emph{$(A,B)$-matching}.

\paragraph{Balanced separators and treewidth}
A \emph{weighting} of~$G$ is a map~${\mathsf{w} \colon V(G) \to \mathbb{R}_{\geq 0}}$ from~$V(G)$ to the non-negative reals. 
We call a weighting~${\mathsf{w} \colon V(G) \to \{ 0,1 \}}$ \emph{binary}. 
For a set~${S \subseteq V(G)}$, we write~$\mathsf{w}(S)$ for the sum~${\sum_{v \in S} \mathsf{w}(v)}$, and for a subgraph~$H$ of $G$, we write~$\mathsf{w}(H)$ for~$\mathsf{w}(V(H))$. 

For a weighting~$\mathsf{w}$ of~$G$ and~${c \in \halftoone}$, 
we call a subgraph~$G'$ of~$G$ \emph{heavy} (with respect to~$\mathsf{w}$ and~$c$) if~${\mathsf{w}(V(G')) > c \cdot \mathsf{w}(V(G))}$. 
Clearly, for any set~${S \subseteq V(G)}$, the graph~${G - S}$ has at most one heavy component. 
We call a set~${S \subseteq V(G)}$ a \emph{$(\mathsf{w},c)$-balanced separator} if no component of~${G-S}$ is heavy. 

In this paper we explore the treewidth of graphs. 
We never use the definition of treewidth directly (see, e.g., \cite[Chapter 12]{Diestel:2025:GraphTheory}); 
instead, we only need a bound on the treewidth in terms of balanced separators.

We use the following result of Harvey and Wood~\cite[Lemma~8]{HarveyWood:2017:TWtied}, formulated as below by Abrishami et~al.~\cite{AbrishamiCDHRSV:2024:ISTD2}. 

\begin{theorem}
    \label{thm:balancedseps}
    Let $G$ be a graph, let ${c \in \halftoone}$, and let $k$ be a positive integer. 
    If $G$ has a $(\mathsf{w}, c)$-balanced separator of size at most $k$ for every binary weighting~$\mathsf{w}$ on~$G$, then 
    \[
        \tw(G) \leq (1-c)^{-1}k\,.
    \]
\end{theorem}

We need the following well-known properties of treewidth (see, e.g., \cite{Bodlaender:1998:TreewidthSurvey}). 

\begin{proposition}\label{prop:tw-compendium}
    The following hold:
    \begin{enumerate}
        \item\label{it:tw-edges} Every $n$-vertex graph of treewidth at most $t$ has at most $tn$ edges.
        \item\label{it:tw-deletion} For every graph $G$ and every $X \subseteq V(G)$, it holds that $\tw(G) \leq \tw(G-X) + |X|$.
        \item\label{it:twgrid} For every integer~${n \geq 2}$, the treewidth of~$\boxplus_{n}$ is at least~$n$. 
        \item\label{it:chordaltw} For any chordal graph~$G$, ${\tw(G) = \omega(G) - 1}$.  
    \end{enumerate}    
\end{proposition}

\section{Forbidden ordered patterns admitting large grids}
\label{sec:grids}

In this section we prove \cref{thm:main}~\ref{it:unbounded}. 

We start by defining three specific orderings of the $n \times n$ grid $\boxplus_n$ that excludes certain patterns as an ordered subgraph.

\begin{theorem}\label{thm:ord-grid}
    Let~$n$ be a positive integer. 
    \begin{enumerate}
        \item $\boxplus_{n}$ is $\{ \abba, \bad,  \adc  \}$-subgraph-free-orderable. 
         \item $\boxplus_{n}$ is $\{\abcabc,\cad, \adb\}$-subgraph-free-orderable.
         \item $\boxplus_{n}$ is \acbd-subgraph-free-orderable. 
    \end{enumerate}
\end{theorem}

\begin{proof}
    Let us denote $\boxplus_n=(V,E)$, where
    \begin{align*}
        & V=\{v_{i,j} \ \mid \ i,j\in [n]\}, \\
        & E=\{v_{i,j}v_{i',j'} \ \mid \ (i'=i \land j'=j+1) \lor (i'=i+1 \land j'=j) \}. 
    \end{align*}
    For every ${\ell \in \{2,\ldots,2n\}}$, we define
    \[
        D_\ell \coloneqq \{ v_{i,j}\in V \ \mid \ i+j=\ell\}.
    \]
    Clearly, $(D_\ell)_{\ell=2}^{2n}$ is a partition of $V$.
    
    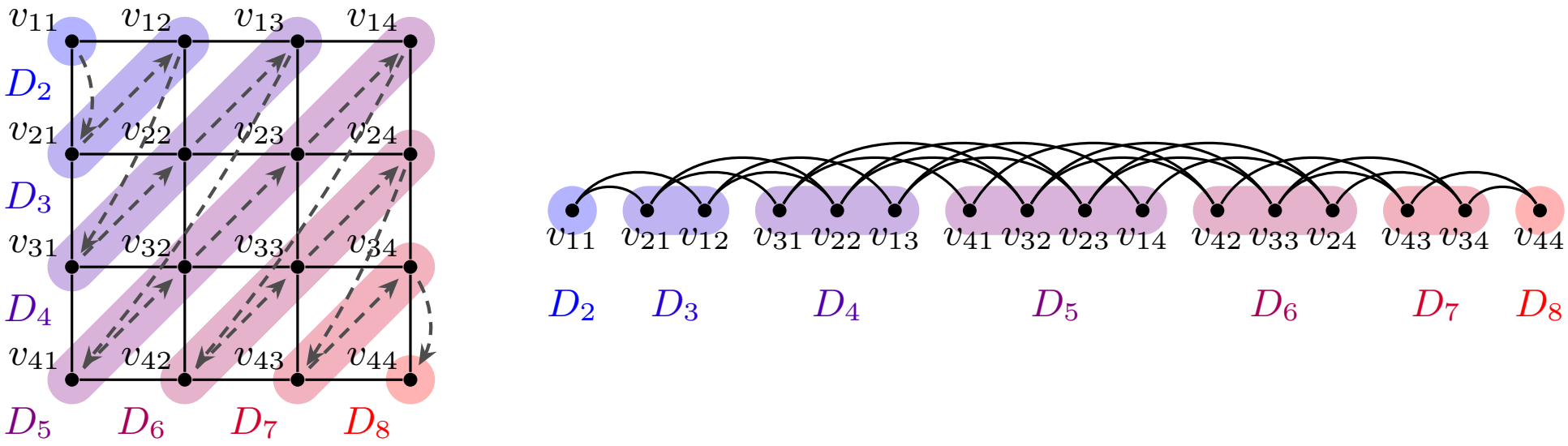
\begin{figure}[htbp]
        \centering

\foreach \l in {2,...,8}{%
  \pgfmathtruncatemacro\p{100*(\l-2)/6}%
  \xglobal\colorlet{D\l}{red!\p!blue}%
}
\ifdefined\gridpos\else\newcount\gridpos\fi

\begin{tikzpicture}[
  vtx/.style   = {circle, fill, inner sep=0pt, minimum size=3.2pt},
  vlab/.style  = {font=\scriptsize, inner sep=1pt},
  edge/.style  = {semithick},
  hull/.style  = {line cap=round, line width=4mm, opacity=.3},
  lab/.style   = {font=\scriptsize},
  order/.style = {thick, black!70, densely dashed,
                  -{Stealth[length=1.7mm,width=1.4mm]}, shorten <=2pt, shorten >=2pt},
]
\def\h{0.92}   
\def\s{0.47}   
\def\gap{0.14} 
\def\xoff{5.0}

\foreach \i in {1,...,4}
  \foreach \j in {1,...,4}
    \node[vtx, label={[vlab]north west:$v_{\i\j}$}] (g-\i-\j) at (\j*\h,-\i*\h) {};

\begin{scope}[on background layer]
  \foreach \l in {2,...,8}{
    \pgfmathtruncatemacro\imin{max(1,\l-4)}
    \pgfmathtruncatemacro\imax{min(4,\l-1)}
    \pgfmathtruncatemacro\ja{\l-\imin}
    \pgfmathtruncatemacro\jb{\l-\imax}
    \ifnum\imin=\imax
      \fill[D\l, opacity=.3] (g-\imin-\ja) circle (2mm);
    \else
      \draw[hull, D\l] (g-\imin-\ja.center) -- (g-\imax-\jb.center);
    \fi
    \node[lab, text=D\l] at ($(g-\imax-\jb)+(-0.35,-0.35)$) {$D_{\l}$};
  }
  \foreach \i in {1,...,4}
    \foreach \j [count=\jj from 2] in {1,...,3}{
      \draw[edge] (g-\i-\j) -- (g-\i-\jj);
      \draw[edge] (g-\j-\i) -- (g-\jj-\i);
    }
\end{scope}

\foreach \l in {2,...,8}{
  \pgfmathtruncatemacro\jmin{max(1,\l-4)}
  \pgfmathtruncatemacro\jmax{min(4,\l-1)}
  \ifnum\jmin<\jmax
    \pgfmathtruncatemacro\jlast{\jmax-1}
    \foreach \j in {\jmin,...,\jlast}{
      \pgfmathtruncatemacro\i{\l-\j}
      \pgfmathtruncatemacro\ii{\i-1}
      \pgfmathtruncatemacro\jj{\j+1}
      \draw[order] (g-\i-\j) -- (g-\ii-\jj);
    }
  \fi
  \ifnum\l<8
    \pgfmathtruncatemacro\ia{\l-\jmax}
    \pgfmathtruncatemacro\jn{max(1,\l-3)}
    \pgfmathtruncatemacro\in{\l+1-\jn}
    \ifnum\jmax=\jn  
      \draw[order] (g-\ia-\jmax) to[bend left=30] (g-\in-\jn);
    \else
      \draw[order] (g-\ia-\jmax) to[bend left=6] (g-\in-\jn);
    \fi
  \fi
}

\global\gridpos=0
\foreach \l in {2,...,8}{
  \pgfmathtruncatemacro\jmin{max(1,\l-4)}
  \pgfmathtruncatemacro\jmax{min(4,\l-1)}
  \foreach \j in {\jmin,...,\jmax}{
    \pgfmathtruncatemacro\i{\l-\j}
    \node[vtx] (r-\i-\j) at (\xoff+\the\gridpos*\s+\l*\gap-2*\gap,-2.5*\h) {};
    \node[vlab, anchor=north] at ($(r-\i-\j)+(0,-0.1)$) {$v_{\i\j}$};
    \global\advance\gridpos by 1
  }
}

\begin{scope}[on background layer]
  \foreach \l in {2,...,8}{
    \pgfmathtruncatemacro\jmin{max(1,\l-4)}
    \pgfmathtruncatemacro\jmax{min(4,\l-1)}
    \pgfmathtruncatemacro\ia{\l-\jmin}
    \pgfmathtruncatemacro\ib{\l-\jmax}
    \ifnum\jmin=\jmax
      \fill[D\l, opacity=.3] (r-\ia-\jmin) circle (2mm);
    \else
      \draw[hull, D\l] (r-\ia-\jmin.center) -- (r-\ib-\jmax.center);
    \fi
    \node[lab, text=D\l, anchor=north]
      at ($(r-\ia-\jmin)!.5!(r-\ib-\jmax)+(0,-0.5)$) {$D_{\l}$};
  }
  \foreach \i in {1,...,4}
    \foreach \j [count=\jj from 2] in {1,...,3}{
      \draw[edge] (r-\i-\j) to[bend left=60] (r-\i-\jj);
      \draw[edge] (r-\j-\i) to[bend left=60] (r-\jj-\i);
    }
\end{scope}
\end{tikzpicture}
        \caption{The grid $\boxplus_4$ and the partition $(D_2,\ldots,D_8)$ (left) and the ordering $\prec_1$ (right).}
        \label{fig:grid1}
    \end{figure}
    
    We construct the ordering~$\prec_1$ of~$V$ so that
    \begin{enumerate}
        \item $D_\ell\prec_1 D_{\ell'}$ for $\ell<\ell'$ and 
        \item for every $\ell \in \{2,\ldots,2n\}$, for $v_{i,j},v_{i',j'}\in D_\ell$, it holds that~$v_{i,j} \prec_1 v_{i',j'}$ if $j<j'$. 
    \end{enumerate}
    This completes the definition of~$\prec_1$; see \cref{fig:grid1} for an illustration of this ordering. 
    Observe that for ${\ell,\ell'\in \{2,\ldots,2n\}}$, there can be an edge between~$D_\ell$ and~$D_{\ell'}$ only if~${\abs{\ell-\ell'}=1}$. 
    In particular, every~$D_\ell$ is an independent set. 
    So let us verify that there are no forbidden subgraphs. 
    
    \begin{claim}
        $\prec_1$ is a \abba-subgraph-free ordering. 
    \end{claim}
    
    \begin{subproof}
        Suppose that there is a copy of \abba with vertices~${u_1 \prec_1 u_2 \prec_1 u_3 \prec_1 u_4}$ and let~$\ell$ be such that~${u_1 \in D_\ell}$. 
        Then ${u_4 \in D_{\ell+1}}$. 
        Therefore, we have ${u_2,u_3\in D_{\ell}\cup D_{\ell+1}}$, and since there is the edge~${u_2u_3}$, 
        it must hold that~${u_2 \in D_{\ell}}$ and ${u_3\in D_{\ell+1}}$. 
        For~${s\in [4]}$, let ${i_s,j_s\in [n]}$ be such that~${u_s=v_{i_s,j_s}}$. 
        Then, since $u_1\prec_1 u_2$ and $u_1,u_2\in D_\ell$, it holds that $j_1<j_2$.
        Similarly, $j_3<j_4$.
        As we also have $i_1+j_1=i_2+j_2=\ell$ and $i_3+j_3=i_4+j_4=\ell+1$, these inequalities yield $i_1>i_2$ and $i_3>i_4$.
        Since $u_1u_4\in E$, either $i_1=i_4$ and $j_4=j_1+1$ or $i_4=i_1+1$ and $j_1=j_4$.
        In the first case, we have $i_2<i_3$, and the edge $u_2u_3$ has to be realized by $i_3=i_2+1$ and $j_3=j_2$. Then, combining $j_1<j_2=j_3<j_4=j_1+1$, we get $j_1< j_2<j_1+1$, which is a contradiction (as $j_1$ and $j_2$ are both integers).
        In the latter case, we have $j_3<j_2$. But $u_2u_3\in E$ and $u_3\in D_{\ell+1}$ imply $j_3\in\{j_2,j_2+1\}$, a contradiction.
        This completes the proof of the claim.
    \end{subproof}

    \begin{claim}
        $\prec_1$ is a \bad-subgraph-free ordering. 
    \end{claim}
    
    \begin{subproof}
        Suppose that there is a copy of \bad with vertices~${u_1 \prec_1 u_2 \prec_1 u_3 \prec_1 u_4}$. 
        Let $\ell$ be such that $u_1\in D_\ell$. Since $u_1u_2,u_1u_4\in E$, it holds that $u_2,u_4\in D_{\ell+1}$.
        Consequently, $u_3\in D_{\ell+1}$.
        Let $i,j\in[n]$ be such that $u_1=v_{i,j}$.
        Then, $\{u_2,u_4\}=\{v_{i,j+1},v_{i+1,j}\}$.
        Moreover, $u_2\prec_1 u_4$ implies that $u_2=v_{i+1,j}$ and $u_4=v_{i,j+1}$.
        Now let $i',j'\in [n]$ be such that $u_3=v_{i',j'}$.
        Since $u_3\in D_{\ell+1}$ and $u_2\prec_1 u_3 \prec_1 u_4$, it holds that $j<j'<j+1$, a contradiction.
        This completes the proof of the claim.
    \end{subproof}

    \begin{claim}
        $\prec_1$ is a \adc-subgraph-free ordering. 
    \end{claim}
    
    \begin{subproof}
        Suppose that there is a copy of \adc with vertices~${u_1 \prec_1 u_2 \prec_1 u_3 \prec_1 u_4}$. 
        Let $\ell$ be such that $u_4\in D_\ell$.
        Since $u_1u_4,u_3u_4\in E$, it holds that $u_1,u_3\in D_{\ell-1}$.
        Consequently, $u_2\in D_{\ell-1}$.
        Let $i,j,i',j'\in [n]$ be such that $u_4=v_{i,j}$ and $u_2=v_{i',j'}$.
        Then $u_1=v_{i,j-1}$ and $u_3=v_{i-1,j}$.
        Since $u_1\prec_1 u_2\prec_1 u_3$, it must hold that $j-1<j'<j$, a contradiction.
        This completes the proof of the claim.
    \end{subproof}
    This completes the proof of (i).

    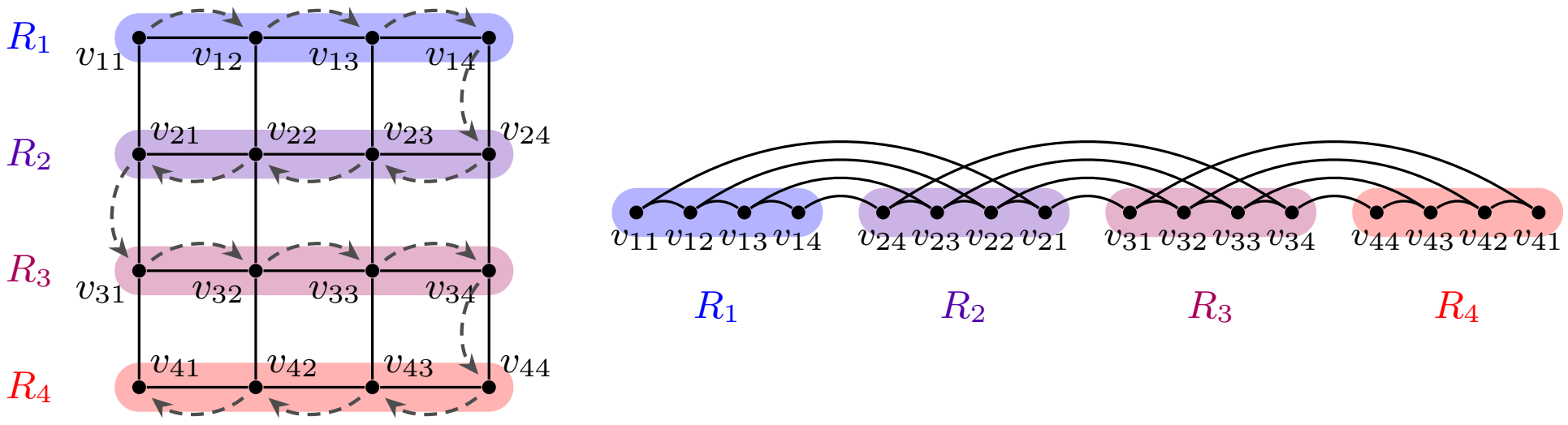
\begin{figure}[htbp]
        \centering
        \begin{tikzpicture}[
  vtx/.style   = {circle, fill, inner sep=0pt, minimum size=3.2pt},
  vlab/.style  = {font=\scriptsize, inner sep=1pt},
  edge/.style  = {semithick},
  hull/.style  = {line cap=round, line width=4mm, opacity=.3},
  lab/.style   = {font=\scriptsize},
  order/.style = {thick, black!70, densely dashed,
                  -{Stealth[length=1.7mm,width=1.4mm]}, shorten <=2pt, shorten >=2pt},
]
\def\h{0.95}   
\def\s{0.44}   
\def\gap{0.25} 
\def\xoff{5.0}

\def\roworder{1/1, 2/-1, 3/1, 4/-1}

\foreach \i in {1,...,4}
  \foreach \j in {1,...,4}
    \pgfmathsetmacro\where{isodd(\i) ? "south west" : "north east"}
    \node[vtx, label={[vlab]\where:$v_{\i\j}$}] (g-\i-\j) at (\j*\h,-\i*\h) {};

\begin{scope}[on background layer]
  \foreach \i in {1,...,4}{
    \draw[hull, R\i] (g-\i-1.center) -- (g-\i-4.center);
    \node[lab, text=R\i, anchor=east] at ($(g-\i-1)+(-0.55,0)$) {$R_{\i}$};
  }
  \foreach \i in {1,...,4}
    \foreach \j [count=\jj from 2] in {1,...,3}{
      \draw[edge] (g-\i-\j) -- (g-\i-\jj);
      \draw[edge] (g-\j-\i) -- (g-\jj-\i);
    }
\end{scope}

\foreach \j [count=\jj from 2] in {1,...,3}{
  \draw[order] (g-1-\j)  to[bend left=40] (g-1-\jj);
  \draw[order] (g-2-\jj) to[bend left=40] (g-2-\j);
  \draw[order] (g-3-\j)  to[bend left=40] (g-3-\jj);
  \draw[order] (g-4-\jj) to[bend left=40] (g-4-\j);
}
\draw[order] (g-1-4) to[bend right=40] (g-2-4);
\draw[order] (g-2-1) to[bend right=40] (g-3-1);
\draw[order] (g-3-4) to[bend right=40] (g-4-4);

\global\gridpos=0
\foreach \i/\dir [count=\k from 0] in \roworder{
  \foreach \t in {1,...,4}{
    \pgfmathtruncatemacro\j{\dir==1 ? \t : 5-\t}
    \node[vtx] (r-\i-\j) at (\xoff+\the\gridpos*\s+\k*\gap,-2.5*\h) {};
    \node[vlab, font=\tiny, anchor=north] at ($(r-\i-\j)+(0,-0.1)$) {$v_{\i\j}$};
    \global\advance\gridpos by 1
  }
}

\begin{scope}[on background layer]
  \foreach \i in {1,...,4}{
    \draw[hull, R\i] (r-\i-1.center) -- (r-\i-4.center);
    \node[lab, text=R\i, anchor=north]
      at ($(r-\i-1)!.5!(r-\i-4)+(0,-0.5)$) {$R_{\i}$};
  }
  \def\rarc#1#2{%
    \pgfextractx{\dimen0}{\pgfpointanchor{#1}{center}}%
    \pgfextractx{\dimen2}{\pgfpointanchor{#2}{center}}%
    \ifdim\dimen0<\dimen2
      \draw[edge] (#1) to[bend left=35] (#2);
    \else
      \draw[edge] (#2) to[bend left=35] (#1);
    \fi}
  \foreach \i in {1,...,4}
    \foreach \j [count=\jj from 2] in {1,...,3}{
      \rarc{r-\i-\j}{r-\i-\jj}
      \rarc{r-\j-\i}{r-\jj-\i}
    }
\end{scope}
\end{tikzpicture}
        \caption{The grid $\boxplus_4$ with the partition $(R_1,R_2,R_3,R_4)$ (left) and the ordering $\prec_2$ (right).}
        \label{fig:grid2}
    \end{figure}

    Now we will define the ordering~$\prec_2$ of~$V$ to prove (ii).
    We start with constructing yet another partition of $V$, which corresponds to the rows of~$\boxplus_n$.
    For every~${i \in [n]}$, we set
    \[
        R_i \coloneqq \{v_{i,j} \in V \ \mid \ j\in [n]\}.
    \]
    We define~$\prec_2$ so that
    \begin{enumerate}
        \item for ${i,i' \in [n]}$ with~${i<i'}$, it holds that~${R_i \prec_2 R_{i'}}$, 
        \item for ${i \in [n]}$ such that~$i$ is odd, it holds that~${v_{i,j} \prec_2 v_{i,j'}}$ if~${j<j'}$, and
        \item for ${i \in [n]}$ such that~$i$ is even, it holds that~${v_{i,j} \prec_2 v_{i,j'}}$ if~${j>j'}$.
    \end{enumerate}
    This completes the definition of~$\prec_2$; see \cref{fig:grid2} for an illustration of this ordering. 
    Observe that every edge is either contained in some $R_i$ or joins some $R_i$ and $R_{i+1}$.

    \begin{claim}
        $\prec_2$ is a \abcabc-subgraph-free ordering.
    \end{claim}
    
    \begin{subproof}
        Suppose that there is a copy of \abcabc with vertices $u_1 \prec_2 u_2 \prec_2 u_3 \prec_2 u_4 \prec_2 u_5 \prec_2 u_6$.
        Let $i,j\in [n]$ be such that $u_1=v_{i,j}\in R_i$.
        By symmetry, let us assume that $i$ is odd.
        Since $u_1u_4\in E$, we have $u_4\in \{v_{i,j+1},v_{i+1,j}\}$.
        
        If $u_4=v_{i,j+1}$, then $u_2,u_3\in R_i$, and there have to be $j',j''\in [n]$ such that $u_2=v_{i,j'}$, $u_3=v_{i,j''}$ and $j<j'<j''<j+1$, a contradiction.
        
        So we have $u_4=v_{i+1,j}$, and $u_2,u_3\in R_i\cup R_{i+1}$.
        Suppose that $u_2\in R_i$ and let $j'\in [n]$ be such that $u_2=v_{i,j'}$.
        Note that $j'>j$ by the fact that $u_1\prec_2 u_2$ and $u_1,u_2\in R_i$ and $i$ is odd.
        Since $u_2u_5\in E$, it holds that $u_5\in R_{i+1}$ and $u_5=v_{i+1,j'}$.
        Then $v_{i+1,j}=u_4\prec_2 u_5=v_{i+1,j'}$, and thus $j>j'$ (as $i+1$ is even), a contradiction.
        
        So $u_2\in R_{i+1}$, and let $j'\in [n]$ be such that $u_2=v_{i+1,j'}$.
        Note that $j'>j$ since $v_{i+1,j'}=u_2\prec_2 u_4=v_{i+1,j}$ and $i+1$ is even.
        Since $u_2\prec_2 u_3\prec_2 u_4$, we have $u_3\in R_{i+1}$.
        Let $j''\in [n]$ be such that $u_3=v_{i+1,j''}$.
        Then $j'>j''>j$. 
        Since $u_2u_5,u_3u_6\in E$ and $u_4\prec_2 u_5\prec_2 u_6$, we have $u_5,u_6\in R_{i+2}$.
        Moreover, $u_5=v_{i+2,j'}$ and $u_6=v_{i+2,j''}$.
        As $i+2$ is odd and $u_5\prec_2 u_6$, it holds that $j'<j''$, a contradiction.
    \end{subproof}

    \begin{claim}
        $\prec_2$ is a \cad-subgraph-free ordering.
    \end{claim}
    
    \begin{subproof}
        Suppose that there is a copy of \cad with vertices~${u_1 \prec_2 u_2 \prec_2 u_3 \prec_2 u_4}$. 
        Let $i,j\in [n]$ be such that $u_1=v_{i,j}$.
        By symmetry, let $i$ be odd.
        Since $u_1u_3,u_1u_4\in E$ and $u_3\prec_2 u_4$, it holds that $u_3=v_{i,j+1}$ and $u_4=v_{i+1,j}$.
        Then $v_{i,j}=u_1\prec_2 u_2 \prec_2 u_3=v_{i,j+1}$, but by the definition of $\prec_2$, there is no vertex between $v_{i,j}$ and $v_{i,j+1}$, a contradiction.
    \end{subproof}

    \begin{claim}
        $\prec_2$ is a \adb-subgraph-free ordering.
    \end{claim}
    
    \begin{subproof}
        Suppose that there is a copy of \adb with vertices~${u_1 \prec_2 u_2 \prec_2 u_3 \prec_2 u_4}$. 
        Let $i,j\in [n]$ be such that $u_4=v_{i,j}$.
        By symmetry, let $i$ be odd.
        Since $u_1u_4,u_2u_4\in E$ and $u_1\prec_2 u_2\prec_2 u_4$, it holds that $u_1=v_{i-1,j}$ and $u_2=v_{i,j-1}$.
        On the other hand, there is no vertex between $u_2=v_{i,j-1}$ and $u_4=v_{i,j}$, a contradiction.
    \end{subproof}
    This completes the proof of (ii).

    \begin{figure}[htbp]
        \centering
        \begin{tikzpicture}[
  vtx/.style   = {circle, fill, inner sep=0pt, minimum size=3.2pt},
  vlab/.style  = {font=\scriptsize, inner sep=1pt},
  edge/.style  = {semithick},
  hull/.style  = {line cap=round, line width=4mm, opacity=.3},
  lab/.style   = {font=\scriptsize},
  order/.style = {thick, black!70, densely dashed,
                  -{Stealth[length=1.7mm,width=1.4mm]}, shorten <=2pt, shorten >=2pt},
]
\def\h{0.95}   
\def\s{0.44}   
\def\gap{0.25} 
\def\xoff{5.0}

\def\roworder{1/1, 3/1, 4/-1, 2/-1}

\foreach \i in {1,...,4}
  \foreach \j in {1,...,4}
    \pgfmathsetmacro\where{isodd(\i) ? "south west" : "north east"}
    \node[vtx, label={[vlab]\where:$v_{\i\j}$}] (g-\i-\j) at (\j*\h,-\i*\h) {};

\begin{scope}[on background layer]
  \foreach \i in {1,...,4}{
    \draw[hull, R\i] (g-\i-1.center) -- (g-\i-4.center);
    \node[lab, text=R\i, anchor=east] at ($(g-\i-1)+(-0.55,0)$) {$R_{\i}$};
  }
  \foreach \i in {1,...,4}
    \foreach \j [count=\jj from 2] in {1,...,3}{
      \draw[edge] (g-\i-\j) -- (g-\i-\jj);
      \draw[edge] (g-\j-\i) -- (g-\jj-\i);
    }
\end{scope}

\foreach \j [count=\jj from 2] in {1,...,3}{
  \draw[order] (g-1-\j)  to[bend left=40] (g-1-\jj);
  \draw[order] (g-3-\j)  to[bend left=40] (g-3-\jj);
  \draw[order] (g-4-\jj) to[bend left=40] (g-4-\j);
  \draw[order] (g-2-\jj) to[bend left=40] (g-2-\j);
}
\draw[order] (g-1-4) to[bend left=8]  (g-3-1);
\draw[order] (g-3-4) to[bend right=40] (g-4-4);
\draw[order] (g-4-1) to[bend left=8]  (g-2-4);

\global\gridpos=0
\foreach \i/\dir [count=\k from 0] in \roworder{
  \foreach \t in {1,...,4}{
    \pgfmathtruncatemacro\j{\dir==1 ? \t : 5-\t}
    \node[vtx] (r-\i-\j) at (\xoff+\the\gridpos*\s+\k*\gap,-2.5*\h) {};
    \node[vlab, font=\tiny, anchor=north] at ($(r-\i-\j)+(0,-0.1)$) {$v_{\i\j}$};
    \global\advance\gridpos by 1
  }
}

\begin{scope}[on background layer]
  \foreach \i in {1,...,4}{
    \draw[hull, R\i] (r-\i-1.center) -- (r-\i-4.center);
    \node[lab, text=R\i, anchor=north]
      at ($(r-\i-1)!.5!(r-\i-4)+(0,-0.5)$) {$R_{\i}$};
  }
  \def\rarc#1#2{%
    \pgfextractx{\dimen0}{\pgfpointanchor{#1}{center}}%
    \pgfextractx{\dimen2}{\pgfpointanchor{#2}{center}}%
    \ifdim\dimen0<\dimen2
      \draw[edge] (#1) to[bend left=35] (#2);
    \else
      \draw[edge] (#2) to[bend left=35] (#1);
    \fi}
  \foreach \i in {1,...,4}
    \foreach \j [count=\jj from 2] in {1,...,3}{
      \rarc{r-\i-\j}{r-\i-\jj}
      \rarc{r-\j-\i}{r-\jj-\i}
    }
\end{scope}
\end{tikzpicture}
        \caption{The grid $\boxplus_4$ with partition $(R_1,R_2,R_3,R_4)$ (left) and the ordering $\prec_3$ (right).}
        \label{fig:grid3}
    \end{figure}
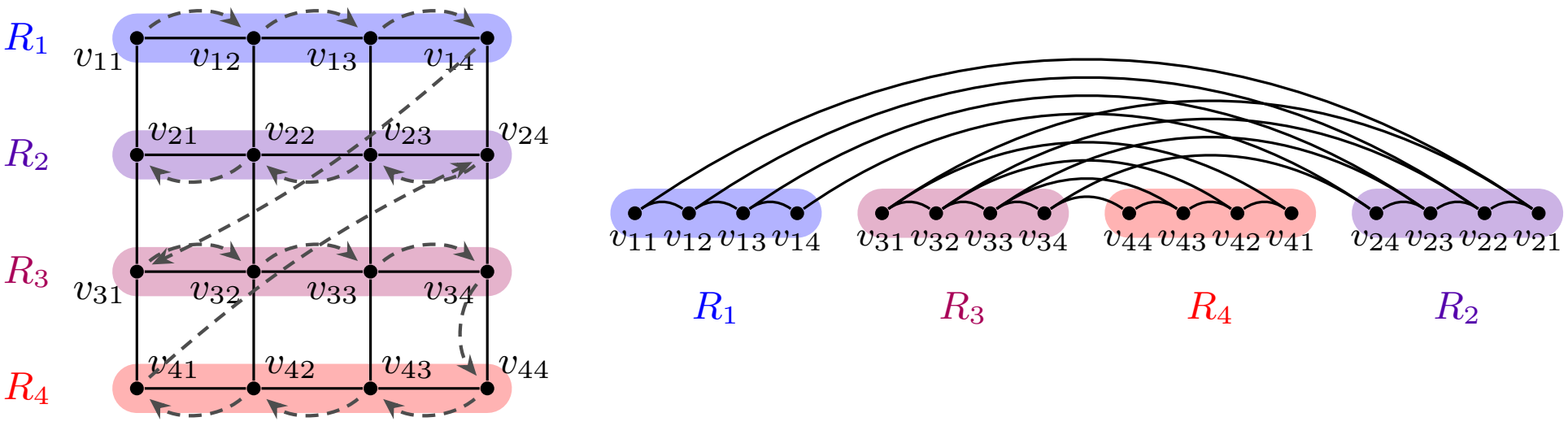

    In order to prove (iii), we define~$\prec_3$ so that 
    \begin{enumerate}
        \item for ${i,i' \in [n]}$ such that~$i$ is odd and~$i'$ is even, it holds that~${R_i \prec_3 R_{i'}}$, 
        \item for ${i,i' \in [n]}$, such that ${i<i'}$ and~${i,i'}$ are odd, it holds that~${R_i \prec_3 R_{i'}}$, 
        \item for ${i,i' \in [n]}$, such that~${i<i'}$ and~${i,i'}$ are even, it holds that~${R_{i' } \prec_3 R_{i}}$,
        \item for odd~${i \in [n]}$ and~${j,j' \in [n]}$ with~${j<j'}$, it holds that~${v_{i,j} \prec_3 v_{i,j'}}$, and
         \item for even~${i \in [n]}$ and~${j,j' \in [n]}$ with~${j<j'}$, it holds that~${v_{i,j'}\prec_3 v_{i,j}}$.
    \end{enumerate}
    This completes the definition of $\prec_3$; see \cref{fig:grid3} for an illustration of this ordering. 

    \begin{claim}
       $\prec_3$ is a \acbd-subgraph-free ordering. 
    \end{claim}
    
    \begin{subproof}
        Suppose that there is a copy of \acbd with vertices~${u_1 \prec_3 u_2 \prec_3 u_3 \prec_3 u_4}$.
        First consider the case that there is $i\in [n]$ such that $u_2,u_3\in R_i$.
        Let us also assume that $i$ is odd.
        Let $j\in [n]$ be such that $u_2=v_{i,j}$.
        Then we have $u_3=v_{i,j+1}$.
        The remaining neighbors of $u_3$ are $v_{i-1,j+1}$, $v_{i+1,j+1}$, and $v_{i,j+2}$.
        Therefore $u_1\in \{v_{i-1,j+1},v_{i+1,j+1},v_{i,j+2}\}$. Since $i$ is odd, $R_i\prec_3 R_{i-1}$ and $R_i\prec_3 R_{i+1}$, so as $u_1\prec_3 u_3$, it holds that $u_1=v_{i,j+2}$.
        But then $u_3=v_{i,j+1}\prec_3 v_{i,j+2}=u_1$, a contradiction.
        Now assume that $i$ is even and let $j\in[n]$ be such that $u_2=v_{i,j}$.
        Then $u_3=v_{i,j-1}$, and the remaining neighbors of $u_2$ are $v_{i-1,j}$ and $v_{i+1,j}$.
        Since $i-1,i+1$ are odd, both $v_{i-1,j}$ and $v_{i+1,j}$ precede $u_2$, and thus there is no vertex that can play the role of $u_4$, a contradiction. 
        
        So now we can assume that $u_2\in R_{i_2}$ and $u_3\in R_{i_3}$, where $i_2$ is odd, $i_3$ is even, and $|i_2-i_3|=1$.
        Let $j\in [n]$ be such that $u_2=v_{i_2,j}$.
        Then we have $u_3=v_{i_3,j}$.
        Since $u_1\prec_3 u_2$ and $u_1u_3\in E$, there is an odd $i_1\in [n]$ such that $u_1=v_{i_1,j}\in R_{i_1}$ and $i_1\leq i_2$. 
        Similarly, there is an even $i_4\in [n]$ such that $u_4=v_{i_4,j}\in R_{i_4}$ and $i_4<i_3$.
        Furthermore, by the existence of edges $u_1u_3$ and $u_2u_4$, we have that $|i_1-i_3|=1$ and $|i_2-i_4|=1$.
        If $i_2>i_3$, then $i_2=i_3+1$, and $|i_2-i_4|=1$ implies that $i_4\in \{i_2-1,i_2+1\}=\{i_3,i_3+2\}$.
        Since we cannot have that $i_3=i_4$ (otherwise $u_3=v_{i_3,j}=v_{i_4,j}=u_4$), it holds that $i_4=i_3+2>i_3$, a contradiction.
        So $i_3>i_2$, which means that $i_3=i_2+1$.
        Then $|i_1-i_3|=1$ implies that $i_1\in \{i_3-1,i_3+1\}=\{i_2,i_2+2\}$.
        Since $i_1\neq i_2$ (otherwise $u_1=v_{i_1,j}=v_{i_2,j}=u_2$), we have $i_1=i_2+2>i_2$, a contradiction.
        This completes the proof of the claim.
    \end{subproof}
    This completes the proof of (iii). 
\end{proof}

These orderings, together with some other trivial orderings, now allow us to prove that the $n \times n$ grid~$\boxplus_n$ is $H$-subgraph-free-orderable for any~$H$ as prescribed by \cref{thm:main}~\ref{it:unbounded}. 

\begin{theorem}
    \label{thm:H-freegrids}
    Let~$n$ be a positive integer, and let~$H$ be an ordered graph that is not an induced subgraph of a graph in 
    \[
        \mathcal{H} \coloneqq \bigcup_{k \geq 0} \{ \extchord, \extchordrev, \extababk\}.
    \]
    Then $\boxplus_{n}$ is $H$-subgraph-free-orderable.
\end{theorem}

\begin{proof}
    We distinguish several cases.
    If~$H$ contains any graph in 
    \[{\{ \abba, \bad, \adc, \abcabc, \cad, \adb,\acbd \}}\] as a subgraph, then the statement follows from~\cref{thm:ord-grid}. 
    
    Furthermore, suppose that~$H$ contains \pthree or \aabb as a subgraph.
    Let $X,Y$ be the bipartition classes of~$\boxplus_n$ and consider an ordering~$\prec$ of the vertex set of~$\boxplus_n$ such that~${X \prec Y}$.
    Then~$\boxplus_n$ with ordering~$\prec$ contains neither $\pthree$ nor $\aabb$ as a subgraph, and thus is $H$-subgraph-free.
    Moreover, observe that if~$H$ contains \ttriangle, then every ordering of~$\boxplus_n$ is $H$-subgraph-free since~$\boxplus_n$ is triangle-free.

    So it remains to show that if~$H$ is not an induced subgraph of a graph in~$\mathcal{H}$, then~$H$ contains a graph from
    \[
        {\mathcal{F} \coloneqq \{ \abba, \bad, \adc, \acbd, \abcabc, \cad, \adb, \pthree, \aabb, \ttriangle\}}
    \]
    as a subgraph.
    Suppose this is not the case. 
    Assume first that~$H$ contains a vertex of degree at least~$3$.
    Then~$H$ contains one of \claw, \revclaw, \pthree as a subgraph.
    Thus~$H$ contains one of $\bad, \adc, \pthree\in\mathcal{F}$ as a subgraph, a contradiction.
    
    So the maximum degree of~$H$ is at most~$2$.
    Suppose now that~$H$ contains a vertex~$v$ of degree~$2$.
    Note that the neighbors of $v$ must be non-adjacent by the fact that~$H$ is \ttriangle-free.
    Since~$H$ is \pthree-subgraph-free, either both neighbors of~$v$ precede~$v$ or both succeed~$v$. 
    By symmetry, assume that~$v$ and its two neighbors~$u,w$ induce \chord, and let~${u \prec w}$.
    Since~$H$ is \pthree-subgraph-free, none of~$u,w$ can have a forward neighbor.
    Furthermore, if~$u$ has a backward neighbor, then~$H$ contains \abba or \acbd as a subgraph, a contradiction. 
    If~$w$ has a backward neighbor, then~$H$ contains \abba, \bad, or \cad as a subgraph, a contradiction.
    Therefore, $u$ and~$w$ are both of degree~$1$.
    Suppose that~$H$ contains an edge~${e=xy}$ with~${x\prec y}$ that is not incident to~${u,v,w}$.
    Since~$H$ is ${\{\bad,\cad\}}$-subgraph-free, each of~${x,y}$ either precedes~$v$ or succeeds~$w$.
    If~${x,y\prec v}$ or~${w\prec x,y}$, then~$H$ contains \aabb as a subgraph.
    So~${x\prec v}$ and~${w\prec y}$.
    But then~$H$ contains \abba as a subgraph, a contradiction.
    Therefore, if~$H$ contains a vertex of degree~$2$, then there are precisely~$2$ edges in~$H$ that form a \chord or \chordrev. 
    Since~$H$ is ${\{ \bad, \adc ,\cad, \adb \}}$-subgraph-free, $H$ has to be an induced subgraph of \extchord or \extchordrev for some~${k\geq0}$, a contradiction. 

    Thus the maximum degree of~$H$ is at most~$1$ and~$H$ consists of a matching and some number of isolated vertices. 
    Since~$H$ is ${\{\abba,\aabb\}}$-subgraph-free, all edges of the matching have to be pairwise crossing. 
    As~$H$ is \abcabc-subgraph-free, the matching consists of at most~$2$ edges, and thus~$H$ is an induced subgraph of \extababk for some~${k\geq 0}$, a contradiction. 
    This completes the proof. 
\end{proof}

Reformulating this theorem slightly, it states that under the premise of \zcref{thm:main}~\ref{it:unbounded}, the class of $H$-free-orderable graphs contains~$\boxplus_n$ for each positive integer~$n$;
we point out here that any ordered graph that is $H$-subgraph-free is also $H$-free.
Since for~${n \geq 2}$, by \cref{prop:tw-compendium}~\ref{it:twgrid}, we have~${\tw(\boxplus_n) \geq n}$ but~${\had(\boxplus_n) \leq 4}$ as $\boxplus_n$ is planar, the class of $H$-free-orderable graphs is not $(\tw,\had)$-bounded. 
This concludes the proof of \zcref{thm:main}~\ref{it:unbounded}. 
\hfill\qed

\section{%
\texorpdfstring{Forbidden ordered patterns that imply linear $(\tw,\had)$-boundedness}%
{Forbidden ordered patterns that imply linear treewidth-Hadwiger-boundedness}}
\label{sec:bounded}

In this section we prove \cref{thm:main}~\ref{it:bounded}.

\subsection{Adding isolated vertices at the beginning or end}
\label{sec:pacman}

We start by showing that adding isolated vertices at the beginning or the end of a forbidden pattern preserves (linear) $(\tw,\had)$-boundedness.

\begin{lemma}
    \label{lem:pacman}
    Let~$H$ be an ordered graph on~$h$ vertices and let~$f$ be a $(\tw,\had)$-bounding function of the class of $H$-free-orderable graphs.
    Let $H^\ast$ be obtained from $H$ by adding an isolated vertex at the beginning or the end of the ordering.
    Then every $H^\ast$-free-orderable graph~$G$ satisfies $\tw(G) \leq (4h^2+1)f(\had(G)) + (2h+1)\had(G)$.
\end{lemma}

\begin{proof}
    We will prove the lemma for the case that~$H^\ast$ was obtained from~$H$ by adding an isolated vertex at the beginning. 
    The other case follows by reversing the orderings of~$G$, $H$, and~$H^\ast$.

    Let~$\prec$ be an $H^\ast$-free ordering of~$G$. 
    We start with the following auxiliary claim that we will use twice. 
    \begin{claim}\label{clm:edges-between-sets}
        Let ${\cZ = \{Z_1,\ldots,Z_p\}}$ be a family of pairwise disjoint sets of vertices such that, for each~${i \in [p]}$, $G[Z_i]$ contains an induced copy of~$H$. 
        Then, for every distinct ${i,j \in [p]}$, there is an edge between~$Z_i$ and~$Z_j$.
    \end{claim}
    
    \begin{subproof}
        Let~$v$ be the first vertex of~${Z_i \cup Z_j}$; by symmetry assume that~${v \in Z_i}$.
        If~$v$ has no edge to~$Z_j$, then it, together with an induced copy of~$H$ in~$Z_j$, forms an induced~$H^\ast$ in~$G$, a contradiction. 
    \end{subproof}

    Let ${\cX = \{X_1,\ldots,X_p\}}$ be a maximal family of pairwise disjoint sets of vertices of~$G$ such that for each~${i \in [p]}$,
    \begin{itemize}
        \item $G[X_i]$ is connected and contains an induced copy of~$H$, and 
        \item ${\abs{X_i} \leq 2h+1}$.
    \end{itemize}
    By \zcref{clm:edges-between-sets}, there is an edge between~$X_i$ and~$X_j$, 
    for any distinct~${i,j \in [p]}$.
    Since every~$X_i$ induces a connected graph, $\cX$ is a $K_p$-minor model with branch sets~$X_i$. 
    Thus, ${p \leq \had(G)}$.
    Consequently, 
    \begin{equation}\label{eq:sizeX}
        \abs{\bigcup \cX} \leq (2h+1)\had(G).
    \end{equation}

    Let us consider the graph~${G' \coloneqq G - \bigcup \cX}$. 
    Note that~$G'$ might still contain induced copies of~$H$. 

    \begin{claim}\label{clm:radius-2-balls}
        Let~${S \subseteq V(G')}$, let~${v \in S}$, and let~$B_2(v,S)$ be the set of vertices at distance in~${G'[S]}$ at most~$2$ from~$v$. 
        Then~${G'[B_2(v,S)]}$ is $H$-free. 
    \end{claim}
    
    \begin{subproof}
        For contradiction, suppose that~${G'[B_2(v,S)]}$ contains an induced copy of~$H$; 
        let~$X$ be its vertex set.
        For each~${x \in X}$, let~$x'$ be a vertex in~${N_{G'[S]}[x] \cap N_{G'[S]}[v]}$;
        it exists by the definition of~$B_2(v,S)$ (possibly~${x = x'}$).
        Let ${X' \coloneqq \{v\} \cup \{ x,x' \ \mid \ x \in X\}}$.
        The set~$X'$ has at most~$2h+1$ vertices, induces a connected subgraph of~${G'[S]}$ (and thus of~$G$) and contains an induced copy of~$H$. 
        Furthermore, it is disjoint from all sets in~$\cX$, which contradicts the maximality of~$\cX$.
    \end{subproof}

    Now let us show that every induced subgraph of~$G'$ has relatively few edges.

    \begin{claim}\label{clm:sparsesubgraphs}
        For any nonempty ${S \subseteq V(G')}$,
        it holds that~${\abs{E(G'[S])} < 2f(\had(G)) \cdot \abs{S}}$.
    \end{claim}
    
    \begin{subproof}
        Let~$v$ be the first vertex of~$S$. 
        Let~$B_2(v,S)$ be the subset of~$S$ defined as in \cref{clm:radius-2-balls}. Notice that every edge of~${G'[S]}$ is contained in one of the sets~$B_2(v,S)$ or~${S \setminus N_{G'[S]}[v]}$. 
        Let~${G'_1 \coloneqq G'[B_2(v,S)]}$ and~${G'_2 \coloneqq G'[S \setminus N_{G'[S]}[v]]}$. 
        We observe that 
        \begin{equation}\label{eq:partitionS}
            \abs{E(G'[S])} \leq \abs{E(G'_1)} + \abs{E(G'_2)}.  
        \end{equation}
        As both these graphs are induced subgraphs of~$G$, their Hadwiger numbers are upper-bounded by~$\had(G)$. 
               
        By \cref{clm:radius-2-balls}, $G'_1$ is $H$-free, and thus by \cref{prop:tw-compendium}~\ref{it:tw-edges} and the assumption of the lemma we have
        \begin{equation}\label{eq:edgesS1}
            \abs{E(G'_1)}
            \leq \tw(G'_1) \ \abs{V(G'_1)}
            \leq f(\had(G'_1)) \ \abs{V(G'_1)}
            \leq f(\had(G)) \ \abs{S}.
        \end{equation}

        Similarly, $G'_2$ is $H$-free: any induced copy of~$H$ in~$G'_2$, together with~$v$, gives an induced copy of~$H^\ast$ in~$G'$ and thus in~$G$.
        Since~${v \notin V(G'_2)}$, we have~${\abs{V(G'_2)} < \abs{S}}$, and as~${f(\had(G)) > 0}$, we obtain
        \begin{equation}\label{eq:edgesS2}
            \abs{E(G'_2)}
            \leq \tw(G'_2) \ \abs{V(G'_2)}
            \leq f(\had(G'_2)) \ \abs{V(G'_2)}
            < f(\had(G)) \ \abs{S}.
        \end{equation}
        Now the claim follows from combining \eqref{eq:partitionS}, \eqref{eq:edgesS1}, and \eqref{eq:edgesS2}. 
    \end{subproof}

    Let~${\cY = \{Y_1,\ldots,Y_q\}}$ be a maximal family of pairwise disjoint subsets of~$V(G')$, each inducing a copy of~$H$.

    \begin{claim}\label{clm:sizeY}
        $\abs{\bigcup \cY} \leq 4h^2 f(\had(G))$. 
    \end{claim}
    \begin{subproof}
        As ${\abs{\bigcup \cY} = qh}$, our goal is to bound~$q$.
        If~${q = 0}$, there is nothing to show, so let us assume that~${q \geq 1}$.
        Consider the graph induced by~${\bigcup \cY}$; it is an induced subgraph of~$G'$. 
        We want to estimate its number of edges. 

        On the one hand, by \cref{clm:edges-between-sets}, ${G'\big[\bigcup \cY \big]}$ has at least $\binom{q}{2}$ edges.
        On the other hand, by \cref{clm:sparsesubgraphs}, its number of edges is less than~${2 f(\had(G)) \ \abs{\bigcup \cY} = 2 f(\had(G)) \ qh}$.
        Combining these two bounds, we obtain 
        \begin{align*}
            q(q-1)/2 &\leq \abs{E\left(G'\left[\bigcup \cY\right]\right)} 
            < 2 f(\had(G)) \ qh\\
            q-1 &< 4 f(\had(G)) \ h\\
            q &  \leq 4 f(\had(G)) \ h.
        \end{align*}
        Consequently, ${\abs{\bigcup \cY} = qh \leq 4h^2 f(\had(G))}$.        
    \end{subproof}
    
    By the maximality of~$\cY$, the graph ${G'' \coloneqq G' - \bigcup \cY = G - (\bigcup \cX \cup \bigcup \cY)}$ is $H$-free, and thus, by the assumption of the lemma, 
    \[
        \tw(G'') \leq f(\had(G'')) \leq f(\had(G)).
    \]
    Combining this bound with \cref{prop:tw-compendium}~\ref{it:tw-deletion}, \eqref{eq:sizeX}, and \cref{clm:sizeY},
    we obtain
    \begin{align*}
        \tw(G) 
        &\leq \tw(G'') + \abs{\bigcup \cX} + \abs{\bigcup \cY} \\
        &\leq f(\had(G)) + (2h+1)\had(G) + 4h^2 \ f(\had(G))\\
        &\leq  (4h^2+1)f(\had(G)) + (2h+1)\had(G).
    \end{align*}
    This completes the proof.
\end{proof}

Repeated application of \zcref{lem:pacman} yields the following corollary.

\begin{corollary}
    \label{cor:hungrypacman}
    Let~$H$ be a fixed ordered graph and
    let~$f$ be a $(\tw,\had)$-bounding function of the class of $H$-free-orderable graphs.
    Let~$H^\ast$ be obtained from~$H$ by adding any number of isolated vertices at the beginning and at the end of the ordering, and let~$h$ be the number of vertices of~$H^\ast$. 
    Then every $H^\ast$-free-orderable graph~$G$ satisfies~${\tw(G) \leq (2h)^{2h} \big( f(\had(G)) + \had(G) \big)}$. 
    In particular, if $H$-free-orderable graphs are linearly $(\tw,\had)$-bounded, so are $H^\ast$-free-orderable graphs. 
\end{corollary}

\begin{proof}
    Let~$k$ be the number of vertices added to~$H$ to obtain~$H^\ast$; clearly~${k \leq h}$.
    Let~${H_0, \ldots, H_k}$ be ordered graphs such that~${H_0 = H}$, ${H_k = H^\ast}$, and, for each~${i \in [k]}$, the graph~$H_i$ is obtained from~$H_{i-1}$ by adding an isolated vertex at the beginning or the end of the ordering.
    Let~${f_0 \coloneqq f}$ and, for~${i \in [k]}$, let~${f_i(x) \coloneqq 4h^2 f_{i-1}(x) + 2hx}$.
    Since each~$H_{i-1}$ has at most~${h-1}$ vertices, and~${4(h-1)^2+1 \leq 4h^2}$ and~${2(h-1)+1 \leq 2h}$, \zcref{lem:pacman} and induction on~$i$ imply that $f_i$ is a $(\tw,\had)$-bounding function of the class of $H_i$-free-orderable graphs.
    As~${2h+1 \leq 4h^2}$, we have~${f_i(x) + x \leq 4h^2 \big( f_{i-1}(x) + x \big)}$ for every~${i \in [k]}$.
    Consequently, every $H^\ast$-free-orderable graph~$G$ satisfies
    \begin{align*}
        \tw(G) \leq f_k(\had(G))
        &\leq (2h)^{2k} \big( f(\had(G)) + \had(G) \big) \\
        &\leq (2h)^{2h} \big( f(\had(G)) + \had(G) \big).
    \end{align*}
    This completes the proof.
\end{proof}

\subsection{%
\texorpdfstring{Excluding $\protect\extchord$ or $\protect\extchordrev$}%
{Excluding extensions of a fork}}
\label{sec:chord}

We now can use the results of \ref{sec:pacman} to observe linear $(\tw,\had)$-boundedness for extensions of $\chord$-free-orderable and $\chordrev$-free-orderable graphs. 

\begin{theorem}
    \label{thm:extchord}
    Let~${k \geq 0}$ be an integer.
    If~$G$ is a $\extchord$-free-orderable or $\extchordrev$-free-orderable graph, then
    \[
        \tw(G) \leq 2(4k+6)^{4k+6} \had(G).
    \]
\end{theorem}

\begin{proof}
    First, let~$\prec$ be a $\chord$-free ordering of~$G$.
    Then, for every vertex~$v$ of~$G$, the neighbors of~$v$ that succeed~$v$ form a clique.
    Thus the ordering of~$G$ is a perfect elimination ordering, and so~$G$ is chordal (see, e.g.,~\cite{HajebiLS:2024:List3ColOrdered}).
    Since ${\omega(G) \leq \had(G)}$, by \zcref{prop:tw-compendium}~\ref{it:chordaltw},
    \[
        \tw(G) = \omega(G) - 1 \leq \had(G).
    \]
    By reversing the ordering, the same holds for $\chordrev$-free orderings.
    Hence, $f(x) = x$ is a $(\tw,\had)$-bounding function of the class of $\chord$-free-orderable graphs and of the class of $\chordrev$-free-orderable graphs.

    The ordered graphs~$\extchord$ and~$\extchordrev$ have~${2k+3}$ vertices and are obtained from~$\chord$ and~$\chordrev$, respectively, by adding~$k$ isolated vertices at the beginning and~$k$ isolated vertices at the end of the ordering.
    Therefore, \zcref{cor:hungrypacman} yields
    \[
        \tw(G) \leq (4k+6)^{4k+6} \big( \had(G) + \had(G) \big) = 2(4k+6)^{4k+6} \had(G). \qedhere
    \]
\end{proof}

\subsection{%
\texorpdfstring{Excluding $\protect\extababk$}%
{Excluding extensions of two crossing edges}}
\label{sec:ababk}

We start by showing that $\ababk$-free-orderable graphs are linearly $(\tw,\had)$-bounded. 
To show this, let us first observe that no edge of an induced matching in a $\ababk$-free ordered graph can be crossed by many other edges.

\begin{lemma}
    \label{lem:smallcrossingsinducedmatchings}
    Let~${k \geq 0}$ be an integer and let~$M$ be an induced matching in a $\ababk$-free ordered graph~${(G,\prec)}$. 
    Then each edge in~$M$ is crossed by at most~$6k$ other edges in~$M$. 
\end{lemma}

\begin{proof}
    Let~${e = ab \in M}$ for~${a \prec b}$ and suppose for a contradiction that there are at least~$6k+1$ edges in~$M$ crossing~$e$. 
    By the pigeonhole principle, there exists a set ${\{ c_id_i \in M \, \mid \, i \in [3k+1]\}}$ of size~$3k+1$ such that
    \begin{enumerate}[label=(\alph*)]
        \item either~$a \prec c_1 \prec \dots \prec c_{3k+1} \prec b \prec d_i$ for all~${i \in [3k+1]}$,
        \item or~$c_i \prec a \prec d_{1} \prec \dots \prec d_{3k+1} \prec b$ for all~${i \in [3k+1]}$. 
    \end{enumerate}
    Let~${I \coloneqq [2k+1] \setminus [k]}$. 
    
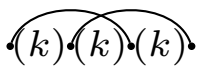
    \begin{figure}[htbp]
        \centering
        \begin{minipage}[t]{0.49\linewidth}
            \centering
            \resizebox{\linewidth}{!}{
\begin{tikzpicture}[
    xscale=1,
    vertex/.style={circle,fill,inner sep=1.8pt},
    interval/.style={decorate,
        decoration={brace,mirror,amplitude=4pt},thick}
]

    \foreach \name/\pos in {
        a/0,c1/1.3,ck/2.7,cj/3.5,ci/4.2,
        cl/5.6,cr/7,b/8.4,dl/9.8,dr/11.2,
        di/12.6,d1/13.8,dlast/15
    }
        \node[vertex] (\name) at (\pos,0) {};
    \foreach \pos in {2,6.3,10.5}
        \node[fill=white,inner sep=2pt] at (\pos,0) {$\cdots$};

    \draw[gray!65] (c1) to[bend left=28] (d1);
    \draw[gray!65] (cj) to[bend left=28] (dl);
    \draw[gray!65] (cr) to[bend left=28] (dlast);
    \draw[thick] (a) to[bend left=28] (b);
    \draw[thick] (ci) to[bend left=28] (di);
    \foreach \name/\lab in {
        a/a,b/b,ci/c_i,di/d_i,c1/c_1,ck/c_k,cl/c_{2k+2},cr/c_{3k+1},dl/d_{j_1},dr/d_{j_k}
    }
        \node[below=3pt] at (\name) {$\lab$};

    \draw[interval] (1,-0.85) -- (3,-0.85)
        node[midway,below=6pt] {$X_1$};
    \draw[interval] (5.2,-0.85) -- (7.4,-0.85)
        node[midway,below=6pt] {$X_2$};
    \draw[interval] (9.4,-0.85) -- (11.6,-0.85)
        node[midway,below=6pt] {$X_3$};
\end{tikzpicture}}\par
            \smallskip
            (a)
        \end{minipage}\hfill
        \begin{minipage}[t]{0.49\linewidth}
            \centering
            \resizebox{\linewidth}{!}{
\begin{tikzpicture}[
    xscale=-1,
    vertex/.style={circle,fill,inner sep=1.8pt},
    interval/.style={decorate,
        decoration={brace,mirror,amplitude=4pt},thick}
]

    \foreach \name/\pos in {
        a/0,c1/1.3,ck/2.7,cj/3.5,ci/4.2,
        cl/5.6,cr/7,b/8.4,dl/9.8,dr/11.2,
        di/12.6,d1/13.8,dlast/15
    }
        \node[vertex] (\name) at (\pos,0) {};
    \foreach \pos in {2,6.3,10.5}
        \node[fill=white,inner sep=2pt] at (\pos,0) {$\cdots$};

    \draw[gray!65] (c1) to[bend left=28] (d1);
    \draw[gray!65] (cj) to[bend left=28] (dl);
    \draw[gray!65] (cr) to[bend left=28] (dlast);
    \draw[thick] (a) to[bend left=28] (b);
    \draw[thick] (ci) to[bend left=28] (di);
    \foreach \name/\lab in {
        a/b,b/a,ci/d_i,di/c_i,c1/d_{3k+1},ck/d_{2k+2},cl/d_k,cr/d_1,dl/c_{j_k},dr/c_{j_1}
    }
        \node[below=3pt] at (\name) {$\lab$};

    \draw[interval] (3,-0.85) -- (1,-0.85)
        node[midway,below=6pt] {$X_2$};
    \draw[interval] (7.4,-0.85) -- (5.2,-0.85)
        node[midway,below=6pt] {$X_1$};
    \draw[interval] (11.6,-0.85) -- (9.4,-0.85)
        node[midway,below=6pt] {$X_3$};
\end{tikzpicture}}\par
            \smallskip
            (b)
        \end{minipage}
        \caption{The two cases in the proof of \zcref{lem:smallcrossingsinducedmatchings} to construct~$\protect\ababk$.}
        \label{fig:matching-crossings}
    \end{figure}

    We assume that (a) holds; case (b) follows by reversing the ordering of~$G$, as reversing the ordering of~$\ababk$ yields~$\ababk$ again. 
    See \zcref{fig:matching-crossings} for an illustration of both cases. 

    Let~${i \in I}$ be such that~$d_j \prec d_i$ for all~${j \in I \setminus \{i\}}$. 
    We define
    \[
        {X_1 \coloneqq \{c_1, \dots, c_k\}},\ 
        {X_2 \coloneqq \{c_{2k+2}, \dots, c_{3k+1}\}}, \textnormal{ and } {X_3 \coloneqq \{ d_j \ \mid \ j \in I \setminus \{i\}\}}. 
    \]
    Clearly, $X_1, X_2, X_3$ are pairwise disjoint independent sets, each of size~$k$, whose union~${X_1 \cup X_2 \cup X_3}$ is independent and disjoint from~$N_G(\{a,b,c_i,d_i\})$ such that 
    \[
        {a \prec X_1 \prec c_i \prec X_2 \prec b \prec X_3 \prec d_i}.
    \]
    Hence, $G[{X_1 \cup X_2 \cup X_3 \cup \{a,b,c_i,d_i\}}]$ is isomorphic to~$\ababk$. 
    %
\end{proof}

This allows us to observe that when partitioning the vertex set into four consecutive intervals, we will not be able to find from the first to the third and from the second to the fourth interval. 

\begin{lemma}
    \label{lem:crossingmatchings}
    Let~${k \geq 0}$ be an integer, let~$(G,\prec)$ be an ordered graph, and let $A \prec B \prec C \prec D$ be a partition of~$V(G)$. 
    Suppose there is an $(A,C)$-matching~$M_1$ and a $(B,D)$-matching~$M_2$, each of size at least~${(24k+1)\had(G) + 1}$. 
    Then~$G$ contains~$\ababk$. 
\end{lemma}

\begin{proof}
    Suppose for a contradiction that~$G$ is $\ababk$-free. 
    Consider the graph~$G'$ obtained from~$G[\bigcup M_1 \cup \bigcup M_2]$ by contracting each edge in~${M_1 \cup M_2}$. 
    Since~$G'$ is a minor of~$G$, $\had(G') \leq \had(G)$. 
    Let~$U_1$, $U_2$ denote the respective sets in~$V(G')$ corresponding to~$M_1$, $M_2$. 
    
    Let~${I \subseteq V(G')}$ be independent. 
    If~${I \cap U_2 \neq \emptyset}$, then by \zcref{lem:smallcrossingsinducedmatchings}, ${\abs{I \cap U_1} \leq 6k}$ since the edge in~$M_2$ corresponding to the vertex in~$U_2$ crosses all edges in~$M_1$ corresponding to the vertices in~${I \cap U_1}$. 

    Hence, for each~${u \in U_2}$, we have~${\alpha(G'[U_1 \setminus N_{G'}(u)]) \leq 6k}$. 
    Therefore, by \zcref{thm:duchetmeyniel}, ${\abs{U_1 \setminus N_{G'}(u)} \leq 12k \had(G)}$. 

    Let~$F$ be a maximal $(U_1,U_2)$-matching in~$G'$. 
    Suppose~$\abs{F} < \abs{U_2}$. 
    Then some~${u \in U_2}$ is unmatched by~$F$ and all neighbors of~$u$ in~$U_1$ are matched. 
    We conclude that ${\abs{U_1} \leq \abs{F} + 12k \had(G)}$. 
    Hence, 
    \[
        \abs{F} \geq \min \{ \abs{U_2}, \abs{U_1} - 12k\ \had(G) \} > (12k+1)\ \had(G). 
    \]

    Let~$G''$ be the graph obtained from~$G'[\bigcup F]$ by contracting~$F$. 
    Then the independent sets in~$G''$ correspond exactly to the induced matchings contained in~$F$. 
    Let~${\{ x_iy_i \ \mid \ i \in [s]\} \subseteq F}$ be an induced matching with~${x_i \in U_1}$ and~${y_i \in U_2}$ for all~${i \in [s]}$. 
    Since~$\{y_1, x_2, \dots, x_s\}$ is independent in~$G'$ we obtain that~${s \leq 6k+1}$, so~${\alpha(G'') \leq 6k+1}$. 
    By \zcref{thm:duchetmeyniel}, 
    \[
        (12k+1)\had(G) < \abs{F} = \abs{V(G'')} \leq (12k+1) \cdot \had(G),
    \]
    a contradiction. 
\end{proof}

\zcref{lem:smallcrossingsinducedmatchings,lem:crossingmatchings} and Menger's Theorem allow us to separate the intervals in the sense that we find a small set~$S$ such that no component of~${G-S}$ contains vertices from all four of the intervals. 

\begin{lemma}
    \label{lem:smalllinkage}
    Let~${k \geq 0}$ be an integer, let~$(G,\prec)$ be a $\ababk$-free ordered graph, and let~$A \prec B \prec C \prec D$ be a partition of~$V(G)$. 
    Then~$G$ contains either an~$(A,C)$-separator or a~$(B,D)$-separator of size at most~$(48k+3)\had(G)$. 
\end{lemma}

\begin{proof}
    Suppose the contrary. 
    Then, by Menger's Theorem~\cite[Theorem 3.3.1]{Diestel:2025:GraphTheory}, there is an~$(A,C)$-linkage~$\mathcal{P}$ and a~$(B,D)$-linkage~$\mathcal{Q}$, each of size at least~$(48k+3)\had(G)+1$.
    We partition~$\mathcal{P}$ into three linkages~$\mathcal{P}_B$, $\mathcal{P}_C$, $\mathcal{P}_D$ depending on which of~$B,C,D$ the second vertex of the path lies in, and we partition~$\mathcal{Q}$ into three linkages~$\mathcal{Q}_A$, $\mathcal{Q}_C$, $\mathcal{Q}_D$ depending on which of~$A,C,D$ the second vertex of the path lies in. 
    See also \zcref{fig:smalllinkage-claims} for an illustration of the situation in the four cases of the following two claims. 

    \begin{claim}
        $\abs{\mathcal{P}_B}, \abs{\mathcal{P}_D} \leq (12k+1)\had(G)$.
    \end{claim}
    
    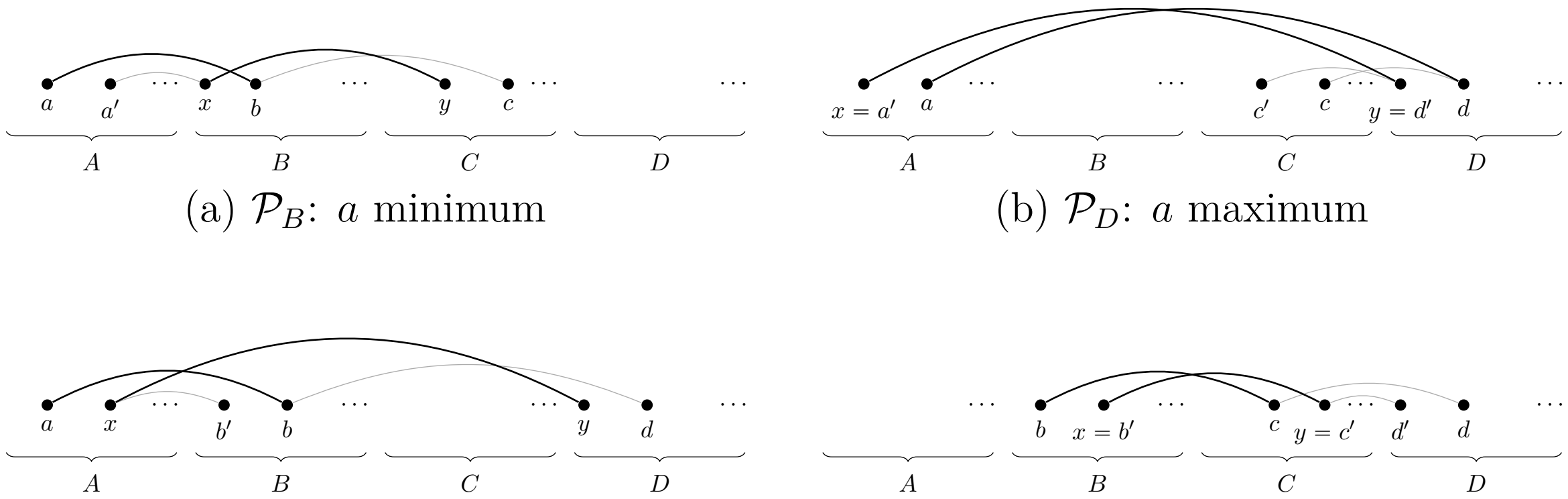
\begin{figure}[htbp]
        \centering
        \begin{minipage}[t]{0.48\linewidth}
            \centering
            \resizebox{\linewidth}{!}{
\begin{tikzpicture}[
    vertex/.style={circle,fill,inner sep=1.8pt},
    interval/.style={decorate,decoration={brace,mirror,amplitude=4pt}},
    remainder/.style={gray!65,thin},
    every node/.style={font=\small}
]
    \path[use as bounding box] (-.4,-1.25) rectangle (11.4,2.4);
    \node[vertex,label=below:{$a$}] (a) at (0.5,0) {};
    \node[vertex,label=below:{$b$}] (b) at (3.8,0) {};
    \node[vertex,label=below:{$c$}] (c) at (7.8,0) {};
    \node[vertex,label=below:{$a'$}] (start) at (1.5,0) {};
    \node[vertex,label=below:{$x$}] (x) at (3,0) {};
    \node[vertex,label=below:{$y$}] (y) at (6.8,0) {};
    \node[inner sep=0pt] at (2.4,0) {$\cdots$};
    \node[inner sep=0pt] at (5.4,0) {$\cdots$};
    \node[inner sep=0pt] at (8.4,0) {$\cdots$};
    \node[inner sep=0pt] at (11.4,0) {$\cdots$};
    \draw[interval] (-0.15,-.75) -- (2.55,-.75) node[midway,below=6pt] {$A$};
    \draw[interval] (2.85,-.75) -- (5.55,-.75) node[midway,below=6pt] {$B$};
    \draw[interval] (5.85,-.75) -- (8.55,-.75) node[midway,below=6pt] {$C$};
    \draw[interval] (8.85,-.75) -- (11.55,-.75) node[midway,below=6pt] {$D$};
    \draw[remainder] (b) to[bend left=22] (c);
    \draw[remainder] (start) to[bend left=22] (x);
    \draw[thick] (a) to[bend left=28] (b);
    \draw[thick] (x) to[bend left=28] (y);
\end{tikzpicture}}\par
            \smallskip
            (a) $\mathcal{P}_B$: $a$ minimum
        \end{minipage}\hfill
        \begin{minipage}[t]{0.48\linewidth}
            \centering
            \resizebox{\linewidth}{!}{
\begin{tikzpicture}[
    vertex/.style={circle,fill,inner sep=1.8pt},
    interval/.style={decorate,decoration={brace,mirror,amplitude=4pt}},
    remainder/.style={gray!65,thin},
    every node/.style={font=\small}
]
    \path[use as bounding box] (-.4,-1.25) rectangle (11.4,2.4);
    \node[vertex,label=below:{$a$}] (a) at (1.5,0) {};
    \node[vertex,label=below:{$d$}] (d) at (10,0) {};
    \node[vertex,label=below:{$c$}] (c) at (7.8,0) {};
    \node[vertex,label=below:{$x=a'$}] (x) at (0.5,0) {};
    \node[vertex,label=below:{$y=d'$}] (y) at (9,0) {};
    \node[vertex,label=below:{$c'$}] (end) at (6.8,0) {};
    \node[inner sep=0pt] at (2.4,0) {$\cdots$};
    \node[inner sep=0pt] at (5.4,0) {$\cdots$};
    \node[inner sep=0pt] at (8.4,0) {$\cdots$};
    \node[inner sep=0pt] at (11.4,0) {$\cdots$};
    \draw[interval] (-0.15,-.75) -- (2.55,-.75) node[midway,below=6pt] {$A$};
    \draw[interval] (2.85,-.75) -- (5.55,-.75) node[midway,below=6pt] {$B$};
    \draw[interval] (5.85,-.75) -- (8.55,-.75) node[midway,below=6pt] {$C$};
    \draw[interval] (8.85,-.75) -- (11.55,-.75) node[midway,below=6pt] {$D$};
    \draw[remainder] (c) to[bend left=22] (d);
    \draw[remainder] (end) to[bend left=22] (y);
    \draw[thick] (a) to[bend left=28] (d);
    \draw[thick] (x) to[bend left=28] (y);
\end{tikzpicture}}\par
            \smallskip
            (b) $\mathcal{P}_D$: $a$ maximum
        \end{minipage}
        
        \medskip
        
        \begin{minipage}[t]{0.48\linewidth}
            \centering
            \resizebox{\linewidth}{!}{
\begin{tikzpicture}[
    vertex/.style={circle,fill,inner sep=1.8pt},
    interval/.style={decorate,decoration={brace,mirror,amplitude=4pt}},
    remainder/.style={gray!65,thin},
    every node/.style={font=\small}
]
    \path[use as bounding box] (-.4,-1.25) rectangle (11.4,2.4);
    \node[vertex,label=below:{$a$}] (a) at (0.5,0) {};
    \node[vertex,label=below:{$b$}] (b) at (4.3,0) {};
    \node[vertex,label=below:{$d$}] (d) at (10,0) {};
    \node[vertex,label=below:{$b'$}] (start) at (3.3,0) {};
    \node[vertex,label=below:{$x$}] (x) at (1.5,0) {};
    \node[vertex,label=below:{$y$}] (y) at (9,0) {};
    \node[inner sep=0pt] at (2.4,0) {$\cdots$};
    \node[inner sep=0pt] at (5.4,0) {$\cdots$};
    \node[inner sep=0pt] at (8.4,0) {$\cdots$};
    \node[inner sep=0pt] at (11.4,0) {$\cdots$};
    \draw[interval] (-0.15,-.75) -- (2.55,-.75) node[midway,below=6pt] {$A$};
    \draw[interval] (2.85,-.75) -- (5.55,-.75) node[midway,below=6pt] {$B$};
    \draw[interval] (5.85,-.75) -- (8.55,-.75) node[midway,below=6pt] {$C$};
    \draw[interval] (8.85,-.75) -- (11.55,-.75) node[midway,below=6pt] {$D$};
    \draw[remainder] (b) to[bend left=22] (d);
    \draw[remainder] (x) to[bend left=22] (start);
    \draw[thick] (a) to[bend left=28] (b);
    \draw[thick] (x) to[bend left=28] (y);
\end{tikzpicture}}\par
            \smallskip
            (c) $\mathcal{Q}_A$: $b$ maximum
        \end{minipage}\hfill
        \begin{minipage}[t]{0.48\linewidth}
            \centering
            \resizebox{\linewidth}{!}{
\begin{tikzpicture}[
    vertex/.style={circle,fill,inner sep=1.8pt},
    interval/.style={decorate,decoration={brace,mirror,amplitude=4pt}},
    remainder/.style={gray!65,thin},
    every node/.style={font=\small}
]
    \path[use as bounding box] (-.4,-1.25) rectangle (11.4,2.4);
    \node[vertex,label=below:{$b$}] (b) at (3.3,0) {};
    \node[vertex,label=below:{$c$}] (c) at (7,0) {};
    \node[vertex,label=below:{$d$}] (d) at (10,0) {};
    \node[vertex,label=below:{$x=b'$}] (x) at (4.3,0) {};
    \node[vertex,label=below:{$y=c'$}] (y) at (7.8,0) {};
    \node[vertex,label=below:{$d'$}] (end) at (9,0) {};
    \node[inner sep=0pt] at (2.4,0) {$\cdots$};
    \node[inner sep=0pt] at (5.4,0) {$\cdots$};
    \node[inner sep=0pt] at (8.4,0) {$\cdots$};
    \node[inner sep=0pt] at (11.4,0) {$\cdots$};
    \draw[interval] (-0.15,-.75) -- (2.55,-.75) node[midway,below=6pt] {$A$};
    \draw[interval] (2.85,-.75) -- (5.55,-.75) node[midway,below=6pt] {$B$};
    \draw[interval] (5.85,-.75) -- (8.55,-.75) node[midway,below=6pt] {$C$};
    \draw[interval] (8.85,-.75) -- (11.55,-.75) node[midway,below=6pt] {$D$};
    \draw[remainder] (c) to[bend left=22] (d);
    \draw[remainder] (y) to[bend left=22] (end);
    \draw[thick] (b) to[bend left=28] (c);
    \draw[thick] (x) to[bend left=28] (y);
\end{tikzpicture}}\par
            \smallskip
            (d) $\mathcal{Q}_C$: $b$ minimum
        \end{minipage}
        \caption{The four cases in the claims of the proof of
        \zcref{lem:smalllinkage}. Each panel shows two representative
        paths from a family of pairwise anticomplete paths.
        The extremal first edge and a crossing edge $xy$ of the other
        path are black; the remaining path edges are grey.
        In each case, selecting one such crossing edge from every other
        path gives an induced matching together with the extremal edge.}
        \label{fig:smalllinkage-claims}
    \end{figure}

    \begin{subproof}
        Let~$\mathcal{P}'_B \subseteq \mathcal{P}_B$ be a subset of pairwise anticomplete paths. 
        Let~$ab$ be the edge of~$\bigcup \mathcal{P}'_B$ with~${a \in A}$ minimal. 
        Each path in~$\mathcal{P}'_B$ except the one containing~$ab$ starts at some~${a' \in A}$ with~${a \prec a' \prec b}$ and ends in~${C \succ b}$. 
        Its internal vertices avoid~$A$, so all its vertices succeed~$a$. 
        As it avoids~$a$ and~$b$, it contains an edge~$xy$ with~${a \prec x \prec b \prec y}$. 
        The set of all these edges together with~$ab$ is an induced matching. 
        By \zcref{lem:smallcrossingsinducedmatchings}, this matching, and hence~$\mathcal{P}'_B$, has size at most~$6k+1$. 
        Consider the graph~$G_B$ obtained from $G[ \bigcup \mathcal{P}_B ]$ by contracting each path in~$\mathcal{P}_B$. 
        Since~$G_B$ is a minor of~$G$, $\had(G_B) \leq \had(G)$. 
        By the observation above, ${\alpha(G_B) \leq 6k+1}$, so by~\zcref{thm:duchetmeyniel}, ${\abs{\mathcal{P}_B} \leq (12k+1) \had(G)}$. 
        
        Analogously to before, we can show~$\abs{\mathcal{P}_D} \leq (12k+1) \had(G)$ by considering that at most~$6k$ edges cross the edge~$ad$ with the maximum endpoint~${a \in A}$ from a set~$\mathcal{P}'_D \subseteq \mathcal{P}_D$ of pairwise anticomplete paths. 
        %
    \end{subproof}

    Analogously, we obtain the following. 
    
    \begin{claim}
        $\abs{\mathcal{Q}_A}, \abs{\mathcal{Q}_C} \leq (12k+1)\had(G)$.
        \hfill{\scalebox{\subqedscale}{$\square$}}
    \end{claim}

    Hence, ${\abs{\mathcal{P}_C}, \abs{\mathcal{Q}_D} > (24k+1)\had(G)}$. 
    Note that since each path in~$\mathcal{P}_C$ and~$\mathcal{Q}_D$ has length~$1$, these sets are~$(A,C)$- and~$(B,D)$-matchings, respectively. 
    But then, by \zcref{lem:crossingmatchings}, $G$ contains~$\ababk$, a contradiction. 
\end{proof}

Finally, we use \zcref{lem:smalllinkage} for a specific interval that, given a binary weighting~$\mathsf{w}$, separates the graph into sets of roughly equal weight. 
This allows us to fin a $(\mathsf{w},\nicefrac{3}{4})$-balanced separator, which together with \zcref{thm:balancedseps}, allows us to obtain the linear $(\tw,\had)$-boundedness. 

\begin{theorem}\label{thm:ababk}
    For each integer~${k \geq 0}$ and each $\ababk$-free-orderable graph~$G$, 
    \[
        \tw(G) \leq (192k + 12)\had(G) + 4.  
    \]
\end{theorem}

\begin{proof}
    Let~$\mathsf{w}$ be a binary weighting of~$G$, and let~$\prec$ be a $\ababk$-free ordering of~$G$. 
    Let~$A \prec B \prec C \prec D$ be a partition of~$V(G)$ such that 
    \[
        {\lfloor \mathsf{w}(V(G))/4 \rfloor \leq \mathsf{w}(A),\mathsf{w}(B),\mathsf{w}(C),\mathsf{w}(D) \leq \lceil \mathsf{w}(V(G))/4 \rceil}.
    \]
    By \zcref{lem:smalllinkage}, $G$ contains either an $(A,C)$-separator or a $(B,D)$-separator of size at most~$(48k+3)\had(G)$. 
    We prove the result for the case of an $(A,C)$-separator~$S$; the other case is analogous. 

    Note that since each component~$K$ of~$G-S$ intersects at most one of~$A$ and~$C$, we have
    \[
        {\mathsf{w}(V(K)) 
        \leq \mathsf{w}(V(G)) - \lfloor \mathsf{w}(V(G))/4 \rfloor 
        = \lceil 3\mathsf{w}(V(G))/4 \rceil}.
    \]
    So either $S$ is a~$(\mathsf{w},\nicefrac{3}{4})$-balanced separator, or the unique heavy component of~${G-S}$ has weight ${\lfloor 3\mathsf{w}(V(G))/4 \rfloor+1}$. 
    By possibly adding one vertex of weight~$1$ from the heavy component of~$G-S$, we obtain a set~$S'$ of size at most~$(48k+3)\had(G) + 1$ that is a~$(\mathsf{w},\nicefrac{3}{4})$-balanced separator. 
    By \zcref{thm:balancedseps}, $\tw(G) \leq (192k + 12)\had(G) + 4$. 
\end{proof}

Note that for~$k=0$, this theorem recovers \zcref{thm:campbell} of Campbell et al.~\cite[Theorem~23]{CampbellDDFGHHWWY:2024} for $\abab$-free-orderable graphs, reducing the multiplicative constant from~$15$ to~$12$. 

To finish the proof of~\zcref{thm:main}~\ref{it:bounded}, we combine \zcref{cor:hungrypacman,thm:ababk} to obtain the following.  

\begin{theorem}
    \label{thm:extababk}
    Let~${k \geq 0}$ be an integer.
    If~$G$ is a $\extababk$-free-orderable graph, then
    \[
        \tw(G) \leq (10k+8)^{10k+8} \left((192k + 13) \had(G) + 4 \right).
    \]
\end{theorem}

\begin{proof}
    Clearly, $\abs{V(\extababk)} = 5k+4$, and it is obtained from~$\ababk$ by adding~$k$ isolated vertices at the beginning and~$k$ isolated vertices at the end of the ordering. 
    Hence, we can combine the $(\tw,\had)$-bounding function from~\zcref{thm:ababk} for~$\ababk$ with the one from~\zcref{cor:hungrypacman} to obtain
    \begin{align*}
        \tw(G) 
        &\leq (2(5k+4))^{2(5k+4)} \left( (192k+12) \had(G) + 4  + \had(G) \right) \\
        &= (10k+8)^{10k+8} \left( (192k+13) \had(G) + 4 \right). 
        \qedhere
    \end{align*}
\end{proof}

To conclude the proof of \zcref{thm:main}~\ref{it:bounded}, note that if $H$ is an induced subgraph of a graph $H'\in \mathcal{H}$, then any $H$-free ordered graph is also $H'$-free.
Consequently, every $H$-free-orderable graph is also $H'$-free-orderable.
Therefore, \zcref{thm:extchord,thm:extababk} together yield \zcref{thm:main}~\ref{it:bounded}. 
\hfill\qed

\section{Conclusion}

We fully answered the question of Campbell et al.~\cite[Open Problem 26]{CampbellDDFGHHWWY:2024} of characterizing the forbidden patterns for ordered graphs yielding linear $(\tw,\had)$-boundedness. 
Classes of graphs defined by forbidding multiple patterns seem to be a natural candidate for further exploration of \zcref{conj:main} in the realm of ordered graphs. 
We conjecture that for any such graph class, \zcref{conj:main} holds. 

\begin{conjecture}
    For every set~$\mathcal{F}$ of ordered graphs, the class of $\mathcal{F}$-free-orderable graphs is either linearly $(\tw,\had)$-bounded or not $(\tw,\had)$-bounded at all. 
\end{conjecture}

Moreover, we ask for a full characterization of this dichotomy. 

\begin{question}
    For which sets~$\mathcal{F}$ of ordered graphs is the class of $\mathcal{F}$-free-orderable graphs linearly $(\tw,\had)$-bounded?
\end{question}

\section*{Acknowledgements}

This work was done at the workshop HOMONOLO 2026. 
The authors would like to thank the organizers of the workshop as well as all participants for providing a productive research atmosphere. 
We are also grateful to Amir Nikabadi for inspiring discussions.

J.~Pascal Gollin was supported in part by the Slovenian Research and Innovation Agency (research project N1-0370).
Paweł Rzążewski was supported by the National Science Centre grant number 2024/54/E/ST6/00094.

\paragraph{AI declaration}
The final form of the proof of \cref{thm:ababk} was found with some help from ChatGPT  (via a grant of access to OpenAI models through the ChatGPT for Academic Researchers program).
Claude Opus 5.5 was used for final polishing of the paper.

\printbibliography

\end{document}